\documentclass[12pt]{article}
\usepackage[margin=1in]{geometry}
\usepackage[T1]{fontenc}
\usepackage{lmodern,microtype}
\usepackage{amsmath,amssymb,amsthm,mathtools,bm}
\usepackage{booktabs,array,enumitem,longtable,xcolor,pict2e,graphicx}
\usepackage{algorithm}
\usepackage[round]{natbib}
\usepackage{xr-hyper}
\usepackage[colorlinks=true,allcolors=blue]{hyperref}
\makeatletter
\let\hyper@natlinkstart\@gobble
\let\hyper@natlinkend\@empty
\let\hyper@natlinkbreak\@firstoftwo
\makeatother
\usepackage{setspace}
\numberwithin{equation}{section}
\newtheorem{theorem}{Theorem}[section]
\newtheorem{proposition}[theorem]{Proposition}

\newtheorem{corollary}[theorem]{Corollary}
\theoremstyle{definition}
\newtheorem{assumption}{Assumption}

\theoremstyle{remark}

\newcommand{\M}{\mathcal M}

\newcommand{\E}{\mathbb E}

\newcommand{\HS}{\mathrm{HS}}
\newcommand{\op}{\mathrm{op}}
\newcommand{\tr}{\operatorname{tr}}

\newcommand{\diag}{\operatorname{diag}}
\newcommand{\argmin}{\operatornamewithlimits{argmin}}

\newcommand{\Exp}{\operatorname{Exp}}
\newcommand{\Log}{\operatorname{Log}}

\graphicspath{{./}{papers/02-minimax-estimation/manuscript/}}
\IfFileExists{supp.aux}{\externaldocument[papertwopeer:][nocite]{supp}[supp.pdf]}{}
\makeatletter
\newcommand{\companionlabel}[3]{%
  \expandafter\gdef\csname r@#1\endcsname{{#2}{}{}{#3}{supp.pdf}}%
  \@ifundefined{r@papertwopeer:paper02-supp-document}{}{%
    \@ifundefined{r@papertwopeer:#1}{}{%
      \expandafter\let\csname r@#1\expandafter\endcsname
        \csname r@papertwopeer:#1\endcsname}}}
\companionlabel{app:basis-extension}{S.A.2}{section*.8}
\companionlabel{app:mean-identification}{S.A.1}{section*.4}
\companionlabel{app:positive-shrinking-gap}{S.B.13}{section*.43}
\companionlabel{cor:ritz-eigenvalues}{S.B.22}{theorem.supp.B.22}
\companionlabel{cor:uniform-direction-estimated-center}{S.B.21}{theorem.supp.B.21}
\companionlabel{pf:thm:metric-multiplier}{S.A.7}{section*.22}
\companionlabel{pf:cor:functional-direction-geometry}{S.B.18}{section*.51}
\companionlabel{prop:anchor-aggregation}{S.A.41}{theorem.supp.A.41}
\companionlabel{prop:rough-mean-constant-C}{S.B.13}{theorem.supp.B.13}
\companionlabel{prop:second-geometry}{S.B.32}{theorem.supp.B.32}
\companionlabel{sec:reordered-basis}{S.A.2}{section*.9}
\companionlabel{sec:tangent-noise}{S.B.8}{section*.34}
\companionlabel{thm:positive-shrinking-gap}{S.B.25}{theorem.supp.B.25}
\companionlabel{thm:rough-spectral-exponent}{S.B.28}{theorem.supp.B.28}
\makeatother
\hypersetup{pdftitle={Manifold-Valued Functional Data Analysis: Estimation and Minimax Rates}}
\title{Manifold-Valued Functional Data Analysis:\\ Estimation and Minimax Rates}
\newcommand{\affiliationnote}[1]{\parbox[t]{\dimexpr\linewidth-1.8em\relax}{\raggedright #1}}
\author{Xiaotian Chang\thanks{\affiliationnote{Division of Mathematical Sciences, Nanyang Technological University, Singapore.\protect\newline
E-mail: \texttt{xiaotian.chang@ntu.edu.sg}.}}\hspace{0.45em}and Qirui Hu\thanks{\affiliationnote{School of Statistics and Data Science, Shanghai University of Finance and Economics, China;\protect\newline
Department of Mathematics, Ruhr University Bochum.\protect\newline
Corresponding author. E-mail: \texttt{huqirui@mail.shufe.edu.cn}.}}}\date{}
\begin{document}
\maketitle

\begin{abstract}
We establish minimax rates for estimating the intrinsic mean, covariance and principal components of a manifold-valued curve from noisy observations. Under integrated squared loss, the mean has the classical phase transition boundaries. Under uniform loss, temporal regularity of individual conditional scores determines whether dense sampling yields parametric risk. In the Fourier model with a known or sufficiently smooth mean and bounded visits per curve, a bound on expected path Sobolev energy gives a log-free covariance rate. Imposing only a mixed Sobolev bound of order $\beta>1/4$ on the kernel incurs a logarithmic factor. A one-sided correction bounds covariance risk when the mean is rough. For components of increasing index, we obtain matching rates for the eigenvalue, eigenfunction and leading principal subspace in a local model with polynomial eigenvalue decay and bounded standardized scores. With only a trajectory bound, rarely active modes can slow spectral estimation even under dense sampling. Curvature can raise the local minimax risk for the mean while lowering it for the covariance. It can also affect an eigenvalue and its projector differently. Simulation results support our findings. The methodologies are illustrated by North Atlantic cyclone data.
\end{abstract}



\setstretch{1.5}
\section{Introduction}\label{sec:main-introduction}\label{paper02-main-document}

How many measurements per curve are needed to recover the mean, the covariance, or a principal direction? The answer depends on how much information a further visit provides about the same subject. For example, storm tracks vary both in where they lie and in how the storms move. A sampling schedule that captures the first source of variation may miss the second. We study this question for curves taking values on a Riemannian manifold.

For real-valued curves, \citet{CaiYuan2011MeanPhaseTransition} showed that independent observation times and a common observation grid yield different minimax rates for mean estimation. Independent times pool information across subjects. A common grid leaves the mean between its nodes unobserved. Uniform convergence and the role of trajectory regularity have been studied by \citet{LiHsing2010UniformRates,ZhangWang2016SparseDense,BergerHermannHolzmann2025}. Sampling frequency affects confidence bands for the mean \citep{CaiHu2025Bands} and tests for mean changes \citep{CaiHu2024Breaks}. For relevant mean differences, it changes the variance but not the $n^{-1/2}$ local detection rate \citep{CaiHu2026Relevant}. Minimax rates instead describe how the best attainable worst-case estimation error varies with sampling frequency.

For covariance estimation, a tensor-product basis exploits regularity in both time arguments \citep{CaiYuan2010Covariance,CaiLiYuan2026CovarianceMinimax}. Low rank and covariance source conditions provide other ways to control the number of coefficients that must be estimated \citep{WongZhang2019,WangWongZhang2022,GuptaSriperumbudur2026}.

For sparse longitudinal data, \citet{YaoMullerWang2005} predict functional principal component scores by conditional expectation. Eigenvalues measure variation along a direction. Estimating the corresponding eigenfunction also requires separating its eigenvalue from neighboring eigenvalues. \citet{HallMullerWang2006} established different sampling requirements for these two targets. On common grids, minimax analyses quantify discretization and spectral separation \citep{Belhakem2025,Bourarach2026}. For random visits, \citet{ZhouWeiYao2025} derived convergence bounds for eigenfunctions of growing index. Under polynomial spectral decay and uniform approximation conditions, \citet{YanYao2026FPCA} give rates for an eigenfunction of increasing index and for a leading principal subspace of increasing dimension. The distinction matters because rotations within a subspace leave its projector unchanged.

For manifold-valued curves, the Fr\'echet mean and the logarithm at the mean provide an intrinsic definition of principal components \citep{DaiMuller2018,LinYao2019}. Sparse longitudinal methods estimate the mean from individual visits and smooth products of transported logarithms to recover the covariance \citep{DaiLinMuller2021,ShaoLinYao2022}. Studies of Fr\'echet regression give local smoothing bounds for the center \citep{PetersenMuller2019,ChenMuller2022,Schotz2022}. Classical intrinsic-mean theory relates the variability of the fitted center to the expected Fr\'echet Hessian and the score covariance \citep{BhattacharyaPatrangenaru2005}. For concentrated data, \citet{Pennec2019} identifies curvature corrections to the covariance of the empirical mean.

{In Euclidean space, an error in an independently estimated mean affects the expected product of two centered observations only to second order. On a manifold, moving the center can change each observation's transported logarithm differently. The first-order terms can then persist. Consequently, even a covariance that is constant in time can be difficult to estimate when the mean varies irregularly. The statistical question is when estimating that mean changes the best attainable covariance or principal component risk.}

We establish minimax rates for the intrinsic mean, covariance, and principal components. For the mean, the integrated risks match the Euclidean rates under both independent observation times and a common grid (Theorem~\ref{thm:main-mean}). Under uniform loss, regularity of the individual subject scores determines whether dense sampling gives parametric risk (Theorem~\ref{thm:uniform-mean} and Corollary~\ref{cor:uniform-regular-scores}).

In the Fourier basis with a known mean or one at least as smooth as the covariance, a bound on expected path Sobolev energy gives a log-free covariance rate. With bounded visits per curve, a mixed Sobolev bound on the kernel alone incurs a logarithmic factor above smoothness $1/4$ (Corollaries~\ref{cor:path-sharp} and~\ref{cor:direct-sharp}, Theorem~\ref{thm:direct-rough}). {When the mean is rough, we correct the centering error at one of the two visits used to estimate covariance. On manifolds of constant nonzero sectional curvature, this covariance bound is sharp in dimension two and, under an additional smoothness condition, in higher dimensions (Theorem~\ref{thm:rough-one}).} At fixed rank in the Fourier model, the validated estimate attains the minimax rate even for vanishing positive eigenvalues when the mean is known or at least as smooth as the covariance (Theorem~\ref{thm:rank-budget-aggregation}).

{Later principal components explain less variation and can be harder to distinguish from their neighbors. When each subject's score is bounded relative to its standard deviation, we obtain matching risks for the variance of a component, its eigenfunction and the leading principal subspace on a local model (Theorem~\ref{thm:growing-full}). The powers governing direction and subspace estimation agree with those of \citet{YanYao2026FPCA} under comparable spectral decay and approximation orders. A bound on the size of each subject's curve alone allows a component to be present in very few subjects. Even with many visits per subject, estimating its direction can then require more subjects (Theorem~\ref{thm:dense-full}).}

For a fixed positive eigenvalue, estimating the energy outside a fitted subspace on independent subjects improves the risk bound. A rough intrinsic center can change the risk exponent (Corollaries~\ref{cor:main-levels} and~\ref{cor:main-rough-spectrum}). Comparing experiments with the same observation probabilities across curvatures gives explicit geometric risk factors for the mean, covariance and spectral components (Theorem~\ref{thm:functional-covariance-geometry} and Sections~\ref{pf:thm:metric-multiplier} and~\ref{pf:cor:functional-direction-geometry} of the supplement). At zero curvature these factors equal one, recovering the risks of the matched Euclidean cases.

The rest of the paper is organized as follows. Section~\ref{sec:main-methodology} defines the observation model and estimators. Section~\ref{sec:main-theory} gives the risk bounds. We recommend reading Table~\ref{tab:main-comparison} at the end of that section, once the losses and smoothness classes have been introduced. It places each rate alongside its flat counterpart and identifies the estimator that attains it. Section~\ref{sec:simulations} reports the simulations, and Section~\ref{sec:cyclone-application} analyzes North Atlantic cyclone tracks. The supplement contains technical lemmas, further results on curvature and proofs.

\section{Methodology}\label{sec:main-methodology}

\subsection{\texorpdfstring{Geometric notation}{Geometric notation}}\label{subsec:geometric-notation}
For two observations on a Euclidean curve, the outer product of their deviations from the mean curve gives a contribution to the covariance. On a manifold each deviation lies in the tangent space at the corresponding point on the mean curve. We use parallel transport to express them in a common tangent space before taking their outer product.

On the response manifold $\M$, write $d\left(p,y\right)$ for geodesic distance and $T_p\M$ for the tangent space at $p$. Within a normal neighborhood of $p$, $\Log_p y$ is the initial velocity of the geodesic that reaches $y$ at unit time; $\Exp_p$ maps that velocity back to $y$. Parallel transport $\mathcal T_{p\to o}$ along the chosen geodesic preserves inner products and lets us compare vectors based at different points.

For a smooth function $f$, the Riemannian Hessian $\operatorname{Hess}f$ is the covariant derivative of its Riemannian gradient $\operatorname{grad}f$ \citep{Boumal2023}. Away from the cut locus, $\operatorname{grad}_p\left[d^2\left(p,y\right)/2\right]=-\Log_p y$. For orthonormal $v,w$ in the same tangent space, our curvature tensor $R$ gives sectional curvature $\left\langle R\left(v,w\right)w,v\right\rangle$ on their plane. On a surface, sectional curvature is Gaussian curvature.

{
The Hessian of half the squared distance measures how sharply an observation identifies a center. Moving the center along the geodesic to the observation gives unit second derivative. Moving it across that geodesic gives a second derivative that depends on curvature and on the distance to the observation. For sectional curvature $k$, set $h_k\left(0\right)=1$ and, for $r>0$, define
\[
 h_k\left(r\right)=
 \begin{cases}
 r\sqrt{k}\cot\left(r\sqrt{k}\right),& k>0,\\
 1,& k=0,\\
 r\sqrt{-k}\coth\left(r\sqrt{-k}\right),& k<0.
 \end{cases}
\]
\begin{proposition}\label{prop:distance-hessian}
Along the minimizing geodesic from $y$ to $p$, suppose every plane containing its tangent has sectional curvature between $k_-$ and $k_+$. Write $r=d\left(p,y\right)>0$. Assume $r$ is below the injectivity radius at $y$ and, if $k_+>0$, below $\pi/\sqrt{k_+}$. Decompose $v\in T_p\M$ into its radial and orthogonal components $v_\parallel$ and $v_\perp$. For $f_y\left(p\right)=d^2\left(p,y\right)/2$,
\[
\begin{aligned}
 \left\|v_\parallel\right\|^2+h_{k_+}\left(r\right)\left\|v_\perp\right\|^2
 &\le \operatorname{Hess}_p f_y\left(v,v\right)\le \left\|v_\parallel\right\|^2+h_{k_-}\left(r\right)\left\|v_\perp\right\|^2 .
\end{aligned}
\]
The radial eigenvalue is one. At constant curvature $k$, every transverse eigenvalue is $h_k\left(r\right)$. At $p=y$ the Hessian is the metric.
\end{proposition}
Indeed, writing $r=d\left(\cdot,y\right)$ gives $\operatorname{Hess} f_y=dr\otimes dr+r\operatorname{Hess} r$. Since $\left\|\operatorname{grad}r\right\|=1$, the radial direction lies in the kernel of $\operatorname{Hess}r$. Applying distance Hessian comparison to the transverse component gives the bounds \citep[Section~2.1.3, equations (2.2)--(2.4)]{AfsariTronVidal2013}. At $y$ the identity follows in normal coordinates. For $k_+>0$, the transverse lower bound is positive only for $r<\pi/\left(2\sqrt{k_+}\right)$.
\par}

\subsection{\texorpdfstring{Observations and statistical targets}{Observations and statistical targets}} 

For subject $i$, let $X_i$ be a continuous random curve on $\left[0,1\right]$ taking values in a fixed connected complete Riemannian manifold $\M$ of dimension $d\ge1$. We observe $m$ pairs $\left(T_{ij},Y_{ij}\right)$ per subject, where $T_{ij}$ is the observation time and $Y_{ij}$ is a noisy measurement of $X_i\left(T_{ij}\right)$. The observation times determine what each additional subject contributes. If subjects are observed at different times, their visits can be pooled to fill gaps along the curve. If all subjects share a grid, each new subject supplies another response at the same nodes. We use the two designs of \citet{CaiYuan2011MeanPhaseTransition}.

\begin{assumption}[Sampling design]\label{ass:design}
Subjects are independent, and the latent trajectories $X_i$ have the common law of $X$. Given $X_i$ and all its observation times, the responses are independent, with $Y_{ij}$ having law $Q_{X_i,T_{ij}}$. The observation times follow one of two designs.

\noindent (i) Independent design. The times are independent uniform draws on $\left[0,1\right]$, independent of the curves.

\noindent (ii) Common design. All subjects share $m$ deterministic ordered times. The largest gap between consecutive times and the distances to the endpoints are $O\left(m^{-1}\right)$, and adjacent times are at least $c/m$ apart for a fixed $c>0$.
\end{assumption}

Our first target is the mean of the latent curves. At each time it is the unique minimizer
\[
 \mu\left(t\right)=\argmin_{p\in\M}\mathbb E\left\{d^2\left(p,X_i\left(t\right)\right)/2\right\}.
\]
Work in a coordinate neighborhood parametrized by $\psi$ and restrict the coordinates to a compact cube $\mathcal D\subset\mathbb R^d$. Let $q=\psi^{-1}\circ\mu$.
In distance expressions we identify $u\in\mathcal D$ with its point on the manifold and write $\ell\left(u,y\right)=d^2\left(u,y\right)/2$.
The derivatives $\nabla_u\ell$ and $\nabla_u^2\ell$ denote the gradient and Hessian in these coordinates. The next condition gives uniform strong convexity on the region used to fit the mean.
\begin{assumption}[Local geometry]\label{ass:chart}
All latent and observed values lie in a compact set $\mathcal Y$, and all global minimizers of their marginal Fr\'echet objectives lie in $\psi\left(\mathcal D\right)$. The coordinates $q\left(t\right)$ stay a fixed positive distance from $\partial\mathcal D$. The loss is twice continuously differentiable in $u$ on a neighborhood of $\mathcal D\times\mathcal Y$. For all $u,v\in\mathcal D$ and $y\in\mathcal Y$, fixed constants $0<\kappa\le\Lambda$, $G$ and $L_\psi$ satisfy
\begin{equation}\label{eq:main-regularity}
 \kappa I_d\preceq\nabla_u^2\ell\left(u,y\right)\preceq\Lambda I_d,
 \qquad \left\|\nabla_u\ell\left(u,y\right)\right\|\leq G,
 \qquad d\left(u,v\right)\leq L_\psi\left\|u-v\right\|.
\end{equation}
\end{assumption}
At $u=0$ in normal coordinates about $o$, the Hessian of $\ell\left(u,o\right)$ is the identity. {By joint continuity, \eqref{eq:main-regularity} holds when both $\psi\left(\mathcal D\right)$ and $\mathcal Y$ lie sufficiently near $o$.} Section~\ref{subsec:main-geometry} relates the expected Hessian to the risk of estimating the mean.
Compact support is also used in sparse intrinsic covariance theory
\citep[Assumption 4.4]{ShaoLinYao2022}.

In Euclidean space with the identity chart, the Hessian of $\ell$ is the identity matrix. A bounded version of the usual functional measurement-error model takes $Y_{ij}=X_i\left(T_{ij}\right)+\varepsilon_{ij}$, with independent, bounded, mean-zero errors independent of the curves and observation times. Either design in Assumption~\ref{ass:design} can be used.
On a manifold, one analogue adds the measurement error in the tangent space at the intrinsic mean.

\begin{equation}\label{eq:main-tangent-model}
 X_i\left(t\right)=\Exp_{\mu\left(t\right)}V_i\left(t\right),\qquad
 Y_{ij}=\Exp_{\mu\left(T_{ij}\right)}
       \left\{V_i\left(T_{ij}\right)+\varepsilon_{ij}\right\},
\end{equation}
Here $V_i\left(t\right)\in T_{\mu\left(t\right)}\M$ has mean zero, and the tangent errors are conditionally independent and mean zero given the latent curve and observation times. Take the tangent vectors in the domain where $\Log_{\mu\left(t\right)}$ inverts $\Exp_{\mu\left(t\right)}$, with latent and observed supports satisfying Assumption~\ref{ass:chart}. Then the expected log at $\mu\left(t\right)$ vanishes for both $X_i\left(t\right)$ and the observed response at time $t$, so both have intrinsic mean $\mu\left(t\right)$. For a general observation law $Q_{X,t}$, Assumption~\ref{ass:mean} states the required marginal identification condition. Section~\ref{app:mean-identification} gives an example in which conditional centering at the latent response changes the marginal mean. Sparse manifold-valued functional data methods also use logarithms and parallel transport \citep{DaiLinMuller2021,ShaoLinYao2022}.

Our second target describes how a subject's deviations from the mean at times $s$ and $t$ vary together. The two logarithms are based at $\mu\left(s\right)$ and $\mu\left(t\right)$, so we first transport them to a common point $o$. Choose $o$ so that the minimizing geodesic from $p$ to $o$ is unique and varies smoothly with $p$ near $\psi\left(\mathcal D\right)$. In an orthonormal frame of $T_o\M$, define
\[
\begin{gathered}
F\left(u,y\right)=\mathcal T_{\psi\left(u\right)\to o}\Log_{\psi\left(u\right)}y,
 ~W_i\left(t\right)=F\left\{q\left(t\right),X_i\left(t\right)\right\},
~C\left(s,t\right)=\mathbb E\left\{W_i\left(s\right)W_i\left(t\right)^\top\right\}.
\end{gathered}
\]
The kernel defines a positive compact operator on
$\mathcal H=L^2\left(\left[0,1\right];\mathbb R^d\right)$. Its eigenvalues are
\mbox{$\lambda_1\geq\lambda_2\geq\cdots\geq0$}, and $P_K$ denotes
the orthogonal projection onto the span of the first $K$ covariance eigenfunctions.
The transport convention fixes how estimated and true covariances
are compared. Changing between orthonormal representations of the
same tangent bundle is unitary and preserves eigenvalues.

For two manifold-valued curves $u,v$ use the intrinsic distances
\[
 d_2\left(u,v\right)^2=\int_0^1 d\left(u\left(t\right),v\left(t\right)\right)^2\,dt,\qquad
 d_\infty\left(u,v\right)=\sup_{0\le t\le1}d\left(u\left(t\right),v\left(t\right)\right).
\]
Covariance and subspace
losses are $\left\|\widehat C-C\right\|_{\HS}^2$ and
$\left\|\widehat P_K-P_K\right\|_{\HS}^2$, respectively, where $\left\|\cdot\right\|_{\HS}$ denotes the Hilbert--Schmidt norm.

For the lower bounds we need room to perturb a trajectory without leaving the class. The coordinate map $\psi$ takes the interior of the fitting cube $\mathcal D$ onto a neighborhood on the manifold.
{
\begin{assumption}\label{ass:rich}
The support contains a ball \mbox{$\overline B\left(o,r_*\right)\subset\mathcal Y$} with $\overline B\left(o,3r_*\right)\subset\psi\left(\operatorname{int}\mathcal D\right)$. The class radii admit sufficiently small nonzero smooth geodesic perturbations about $o$.
\end{assumption}
\par}
In Assumption~\ref{ass:rich}, the support, trace and smoothness bounds leave a fixed positive margin after the background modes have been included. For example, a rank-one path $Sf$, where $S$ is a fair sign, requires radius $\left\|f\right\|_\infty$, trace $\left\|f\right\|_2^2$ and squared mixed norm $\left\|f\right\|_{H^\beta}^4$ in the Fourier basis.

\subsection{Estimation}\label{sec:proposed-method}

The sampling design determines how we borrow information across time. Under independent sampling, each new subject contributes observations at new times. We pool nearby observations and fit a piecewise polynomial in local coordinates by minimizing squared geodesic distance.

Let $\alpha$ be the H\"older smoothness of the mean coordinates in Assumption~\ref{ass:mean}. Divide $[0,1]$ into $J_\mu$ equal intervals and consider curves $u\colon[0,1]\to\mathcal D$ whose coordinates are polynomials of degree at most $\lceil\alpha\rceil-1$ on each interval. We constrain the Bernstein coefficients to lie in $\mathcal D$. For $\alpha>1$, adjacent pieces share their endpoint coefficient so that the fit is continuous. For a group $I_0$ of $n_0$ subjects whose visit times pass the sampling check below, we estimate the mean by
\begin{equation}\label{eq:main-mean-fit}
 \widehat q\in\argmin_{u}\frac{1}{n_0m}
 \sum_{i\in I_0}\sum_{j=1}^m \ell\left\{u\left(T_{ij}\right),Y_{ij}\right\},
 \qquad \widehat\mu=\psi\circ\widehat q.
\end{equation}
For $0<\alpha\le1$, we simply compute a constrained Fr\'echet mean within each interval. For $1<\alpha\le2$, we join the fitted values at consecutive knots by straight lines in coordinates. Shorter intervals capture finer variation but contain fewer observations. For integrated squared loss, we start with
\[
 J_\mu\asymp\min\left\{n_0^{1/(2\alpha)},(n_0m)^{1/(2\alpha+1)}\right\}.
\]

On a common grid, additional subjects improve precision at the nodes but provide no observations between them. We first compute the constrained Fr\'echet mean at each node. To estimate the mean at time $t$, we interpolate the fitted coordinates using the $\lceil\alpha\rceil$ consecutive nodes nearest to $t$, project the result onto $\mathcal D$ and map it back to the manifold through $\psi$. If $m<\lceil\alpha\rceil$, we use a fixed point of $\psi(\mathcal D)$ for all $t$.

A single visit contributes to estimating the mean. A second visit to the same subject tells us how deviations from the mean at two times vary together. Suppose for a moment that the mean is known. For a subject seen at $s$ and $t$, let $Z_{i1}$ and $Z_{i2}$ be the two logs transported to the anchor. The outer product $Z_{i1}Z_{i1}^\top$ includes measurement variation. Under Assumption~\ref{ass:pairs}, $Z_{i1}Z_{i2}^\top$ has expectation $C(s,t)$ conditional on the two visit times, for almost every $(s,t)$.

Under the independent design, the visit times are uniform. We can therefore estimate each kernel coefficient by weighting the pairs with the corresponding time basis functions. In practice, we fit the mean on $I_0$ and use $Z_{ij}=F\{\widehat q(T_{ij}),Y_{ij}\}$ on a disjoint group $I_1$. For an orthonormal time basis $\{\phi_k\}$ and $m\ge2$, we estimate the coefficient of $\phi_k\otimes\phi_l$ by averaging over all ordered pairs of distinct visits,
\begin{equation}\label{eq:direct-coefficients}
 \widehat C_{kl}=
 \frac{1}{|I_1|m(m-1)}\sum_{i\in I_1}\sum_{j\ne r}
 \phi_k(T_{ij})\phi_l(T_{ir})Z_{ij}Z_{ir}^\top.
\end{equation}
The mixed smoothness bound in Assumption~\ref{ass:cov}(i) penalizes coefficients according to the product $kl$. At cutoff $J=16$, for example, we retain $(1,16)$ and $(4,4)$ but discard $(16,16)$. Of the $16^2=256$ coefficient blocks in the full square, just $50$ remain. We can still capture fine variation in one time argument when the kernel varies slowly in the other. For general $J$, retaining the hyperbolic cross $\mathcal I_J$ gives the direct estimate
\[
 \widehat C_J=\sum_{(k,l)\in\mathcal I_J}\widehat C_{kl}\,\phi_k\otimes\phi_l,
 \qquad \mathcal I_J=\{(k,l):kl\le J\}.
\]
Including both orders in \eqref{eq:direct-coefficients} makes $\widehat C_J$ self-adjoint. Setting its negative eigenvalues to zero gives $\widehat C_J^+$ and can only reduce the Hilbert--Schmidt distance to $C$.

When a few directions explain most of the variation, we can learn much of the kernel from how $C$ acts on those directions. Consider a rank-one covariance. If $C=\lambda u\otimes u$ with $\lambda>0$ and $\|u\|=1$, then $Cf=\lambda\langle u,f\rangle u$. Even if $f$ is only a rough guess for the eigenfunction, $Cf$ points along $u$ whenever $\langle u,f\rangle\ne0$.

For $R$ preliminary orthonormal directions collected in a frame $\mathsf F$, we estimate $G=C\mathsf F$ and the $R\times R$ matrix $A=\mathsf F^*C\mathsf F$. If $C$ has rank $R$ and $A$ is invertible, the Nystr\"om identity gives $C=GA^{-1}G^*$ \citep{WilliamsSeeger2001,GittensMahoney2016}. A direction with little variance can make the estimated inverse unstable, so we add a ridge to the estimate of $A$ before inversion.

The rank budget $R$ limits only the ridge fit. If more than $R$ components contribute, the direct fit can capture variation that the ridge fit misses. To choose the weights, we compare convex combinations of the fits with the pair estimate from a fresh group of subjects. Because visits to the same subject share a trajectory, we hold out entire subjects. Algorithm~\ref{alg:main-estimation} takes the closest combination in Hilbert--Schmidt norm and averages the results over four rotations.

\begin{algorithm}[htbp]
\normalsize
\caption{Combining direct and ridge covariance estimates by subject-level validation}\label{alg:main-estimation}
\raggedright
\textit{Input.} Observations $(T_{ij},Y_{ij})$ with $n\ge40$ and $m\ge2$, chart, anchor, fitting cube, log bound $B$, smoothness orders $(\alpha,\beta)$ and rank budget $R\ge1$.

Order the subjects independently of the outcomes and divide them into four nearly equal groups. For $r=1,\ldots,4$, start at group $r$, read the list cyclically and split it again into four nearly equal groups $(I_0,I_A,I_t,I_v)$.
\begin{enumerate}[leftmargin=*,itemsep=2pt]
\item Fit the mean on $I_0$. Independently, use $I_A$ to estimate the $R$ directions in $\mathsf F$.
\item With this mean, compute the direct fit $C_1$ and the ridge fits $C_2(\tau)$ and $C_2(\widehat\tau)$ on $I_t$ as in \eqref{eq:two-candidates}. Pool $I_A$ and $I_t$ for five more direct fits at cutoffs $\lceil c_jJ_H\rceil$, $j=1,\ldots,5$, with fixed positive multipliers. Apply the same projection as for $C_1$. Denote the resulting candidate set by $\mathcal C_r$.
\item With the same mean, compute $\widehat C_v$ on $I_v$ by \eqref{eq:direct-coefficients} in the candidates' common coefficient space. Choose
\[
 \widehat C^{(r)}=\argmin_{D\in\operatorname{conv}(\mathcal C_r)}
                      \left\|D-\widehat C_v\right\|_{\HS}^2 .
\]
\end{enumerate}
\noindent\textit{Return.} $\widehat C=\tfrac14\sum_{r=1}^4\widehat C^{(r)}$ at the anchor, its ordered eigenvalues and spectral projectors.
\end{algorithm}

The direct fit uses $n_t=|I_t|$ training subjects. Raising the cutoff $J_H$ retains more coefficients at the cost of greater sampling variation. Pairs that share a visit account for the first term in $a_{n,m}$ below. The second accounts for the remaining variation across the $O(J_H\log J_H)$ blocks in the hyperbolic cross. We take
\[
 a_{n,m}=\frac{1}{m}+\frac{\log n}{m(m-1)},\qquad
 J_H\asymp\min\left\{n_t^{1/(2\beta)},
                   (n_t/a_{n_t,m})^{1/(2\beta+1)}\right\}.
\]
The covariance simulations use $1+\log n_t$ in place of $\log n_t$ in this cutoff.

The ridge fit uses $J_0$ frequencies to find the preliminary directions and $J$ to estimate how $C$ acts on them. The ridge level accounts for uncertainty in both the covariance and the mean. Let $n_e$ be the smallest of the four group sizes, $M=B^2$ and $b_\nu(n,m)=n^{-1}+(nm)^{-2\nu/(2\nu+1)}$. We use
\begin{equation}\label{eq:proposed-ridge-resolutions}
\begin{aligned}
 v_n&=b_{\beta}(n_e,m)+b_{\alpha}(n_e,m), &
 \tau&\asymp M\sqrt{v_n},\\
 J_0&\asymp\max\left\{1,R/d,v_n^{-1/(4\beta)}\right\}, &
 J&\asymp\min\left\{n_e^{1/(2\beta)},(n_em)^{1/(2\beta+1)}\right\}.
\end{aligned}
\end{equation}

We take integer resolutions with $dJ_0\ge R$. To limit the influence of noisy estimates at either stage, we take the medoid of five fits on separate groups. We select the fit with the smallest median distance to all five, counting itself and breaking ties in group order. If three fits cluster together, the selected fit stays close to them even when the other two are far away. We also apply a common projection $\Pi_M$ to covariance estimates. It sets negative eigenvalues to zero and rescales the rest if their Euclidean norm exceeds $M$.

To construct $\mathsf F$, take ten disjoint groups of size $\lfloor |I_A|/10\rfloor$ from $I_A$ and pair them in order. In each pair, fit a mean on the first group and use it on the second to estimate all coefficients with $k,l\le J_0$ by \eqref{eq:direct-coefficients}. Apply $\Pi_M$ and take the leading $R$ eigenvectors of the medoid of these five estimates in Hilbert--Schmidt norm.

With $\mathsf F$ fixed, return to the mean fitted on $I_0$. Split $I_t$ into five nearly equal blocks. On each block, multiply the coefficient matrix from \eqref{eq:direct-coefficients} by $\mathsf F$ on the right and retain the first $J$ output frequencies to estimate $G$. To estimate $A$, multiply the same matrix on the left by $\mathsf F^*$ and on the right by $\mathsf F$. Project the estimate of $G$ onto the Hilbert--Schmidt ball of radius $M$ and that of $A$ by $\Pi_M$. Write $(\bar G,\bar A)$ for the medoid of the five pairs in the product norm. The two basic fits on $I_t$ are
\begin{equation}\label{eq:two-candidates}
 C_1=\Pi_M\widehat C_{J_H},\qquad
 C_2(\tau)=\Pi_M\left\{\bar G\left(\bar A+\tau I_R\right)^{-1}\bar G^*\right\}.
\end{equation}
The bound $B$ can far exceed the typical length of a transported log. For a second ridge fit we use the observed lengths on $I_t$. With $\epsilon_{\rm mach}$ denoting machine precision, set
\[
 \widehat\tau^2=v_n\max\left\{\epsilon_{\rm mach},
 \frac{\sum_{i\in I_t}\sum_{j\ne k}\|Z_{ij}\|^2\|Z_{ik}\|^2}
 {n_tm(m-1)}\right\}.
\]

For the mean fit in \eqref{eq:main-mean-fit}, we check that the visit times are sufficiently spread out within each interval to estimate the polynomial coefficients. Let $b$ collect the Legendre polynomials of degree up to $\lceil\alpha\rceil-1$ on each interval, extended by zero elsewhere and rescaled to be orthonormal in $L^2[0,1]$. Under uniform sampling the empirical Gram matrix
\[
 \widehat G_{J_\mu}=\frac{1}{n_0m}\sum_{i\in I_0}\sum_{j=1}^m
 b\left(T_{ij}\right)b\left(T_{ij}\right)^\top
\]
has expectation $I$. If $\lambda_{\min}(\widehat G_{J_\mu})<1/2$, we reduce the number of intervals one at a time until the check passes. If the check fails at resolution one, we use a fixed point of $\mathcal D$. At any resolution that passes, the objective is strongly convex in the coefficients. The Bernstein basis functions are nonnegative and sum to one, so the coefficient constraints keep the fitted curve in $\mathcal D$.

For each preliminary mean fit in Algorithm~\ref{alg:main-estimation}, we use the same rule with $n_0$ equal to the group size and solve \eqref{eq:main-mean-fit} to a dual gap of at most $n_0^{-2}$.

Once the mean is fitted, a single pass over the visits suffices for \eqref{eq:direct-coefficients}. For each subject, sum the features $x_{ij}=(\phi_k(T_{ij})Z_{ij,a})_{k,a}$ to get $s_i=\sum_j x_{ij}$. The outer product $s_i s_i^\top$ includes every ordered pair. Removing the terms that pair a visit with itself gives the subject's contribution
\[
 \frac{s_i s_i^\top-\sum_j x_{ij}x_{ij}^\top}{m(m-1)}.
\]
For the direct fit at cutoff $J$, accumulating the retained blocks costs $O\{nm(dJ+d^2J\log J)\}$ operations after computing the residuals and before the eigendecomposition.

Theorem~\ref{thm:rank-budget-aggregation} shows why we combine the fits. The estimator retains the direct risk bound for unrestricted rank and attains the univariate rate at fixed rank when $\alpha\ge\beta$. Section~\ref{sec:main-theory} also develops corrections for a rough mean and for estimating positive eigenvalues.

\section{Theoretical results}\label{sec:main-theory}

We first ask how accurately repeated visits determine the mean curve, then how accurately pairs of visits determine its covariance. For principal components, estimating the size of a component and recovering its direction lead to different sampling requirements. We finally compare risks across geometries while holding the observation law of the labels fixed.

The risks $\mathfrak R_\mu$, $\mathfrak R_C$ and $\mathfrak R_{P_K}$ are the infima, over measurable estimators, of the worst expected squared losses for the respective targets.
All constants are uniform over classes with fixed geometry, support and smoothness radii. Spectral and anchor conditioning bounds are fixed except where the gap $\delta$ shrinks.

\subsection{Mean estimation}
The data record noisy responses, while the target is the mean of the latent curves. The first condition below ensures that minimizing the observed population loss recovers that mean at each observation time. The second determines how much can be learned at a time between visits.
{
\begin{assumption}[Mean model]\label{ass:mean}
At each design time $t$, the observed marginal law induced by $Q_{X,t}$ satisfies
\begin{equation}\label{eq:main-mean-identification}
 \mathbb E\left\{\Log_{\mu\left(t\right)}Y\mid T=t\right\}=0\quad\text{in }T_{\mu\left(t\right)}\M.
\end{equation}
For an unknown mean, $q$ belongs to the coordinate H\"older ball of fixed order $\alpha>0$ and radius $L$: with $p=\left\lceil\alpha\right\rceil-1$, the sum of the sup norms of its derivatives of orders $0,\ldots,p$ and the $\left(\alpha-p\right)$-H\"older seminorm of $q^{\left(p\right)}$ is at most $L$. 
\end{assumption}
\par}
{
In coordinates the score is $-\left(D\psi_u\right)^*\Log_{\psi\left(u\right)}Y$, where the adjoint uses the tangent metric and the Euclidean inner product. Since $D\psi_u$ is invertible, \eqref{eq:main-mean-identification} makes the expected score zero at the true mean. This tangent-space characterization is also used by \citet{DaiMuller2018}. In Euclidean space the condition reduces to $\mathbb E\left(Y\mid T=t\right)=\mu\left(t\right)$. The H\"older condition is on the population mean in coordinates \citep[Chapter~1]{Tsybakov2009}.
\par}
For integrated loss, a fit on $J$ intervals balances squared approximation error $O\left(J^{-2\alpha}\right)$ against temporal sampling error of order $J/\left(nm\right)$ under the independent design. Variation between the $n$ subjects contributes a separate $n^{-1}$ term. On a common grid the data determine a mean at each node, and interpolation determines the error between nodes.

\begin{theorem}[Integrated mean risk]\label{thm:main-mean}
Under Assumptions~{\ref{ass:design}, \ref{ass:chart} and \ref{ass:mean} (also \ref{ass:rich} for the lower bounds)}, for $m\ge1$,
\[
 \mathfrak R_\mu^{\rm ind}\asymp b_\alpha\left(n,m\right):=n^{-1}+\left(nm\right)^{-2\alpha/\left(2\alpha+1\right)},\qquad
 \mathfrak R_\mu^{\rm grid}\asymp n^{-1}+m^{-2\alpha}.
\]
The fit in \eqref{eq:main-mean-fit} and the grid interpolant attain the respective rates.
\end{theorem}

Thus $b_\alpha\left(n,m\right)$ reflects the pooled time coverage under the independent design. On a common grid, even infinitely many subjects leave an interpolation error of order $m^{-2\alpha}$. Both designs reach the between-subject rate at $m\asymp n^{1/\left(2\alpha\right)}$ \citep{CaiYuan2011MeanPhaseTransition}. The independent-design upper rate also holds for a design density between fixed positive bounds, using half its lower bound as the Gram threshold.

Uniform loss asks for accuracy at the worst time. Local measurement errors now enter through their maximum, and the subject curves can fluctuate across time even when the population mean is smooth.

\begin{theorem}[Uniform mean risk]\label{thm:uniform-mean}
Under Assumptions~{\ref{ass:design}, \ref{ass:chart} and \ref{ass:mean} (also \ref{ass:rich} for the lower bounds)}, with no uniform time regularity condition on the individual paths or scores and with squared loss $d_\infty^2$,
\[
 \mathfrak R_{\mu,\infty}^{\rm ind}\asymp
 \frac{\log\left(n\right)}{n}+
 \left\{\frac{\log\left(n\right)}{nm}\right\}^{2\alpha/\left(2\alpha+1\right)},\qquad
 \mathfrak R_{\mu,\infty}^{\rm grid}\asymp
 \frac{\log\left(n\right)}{n}+m^{-2\alpha}.
\]
\end{theorem}

{
The dense-sampling term $\log\left(n\right)/n$ comes from variation across subjects. To see when that term can be reduced, consider the part of the score that remains after averaging over measurement noise within a subject.
\begin{assumption}[Score regularity]\label{ass:score}
For fixed $A,\nu>0$, the conditional score satisfies, almost surely,
\[
 \left\|g_X\left(t\right)-g_X\left(s\right)\right\|\le A\left|t-s\right|^\nu,
 \qquad
 g_X\left(t\right)=\E\left\{\nabla_u\ell\left(q\left(t\right),Y\right)\mid X,T=t\right\}.
\]
\end{assumption}
The minimax class includes constant random scores and smooth means with independent visit noise.
\par}
In the Euclidean additive model with conditionally mean-zero noise, $g_X\left(t\right)=\mu\left(t\right)-X\left(t\right)$. The H\"older bound in Assumption~\ref{ass:score} may also have a random constant with bounded second moment, as in \citet{BergerHermannHolzmann2025}.

\begin{corollary}\label{cor:uniform-regular-scores}
Under the assumptions of Theorem~\ref{thm:uniform-mean} and Assumption~\ref{ass:score}, put $u_\alpha=n^{-1}+\left\{\log\left(n\right)/\left(nm\right)\right\}^{2\alpha/\left(2\alpha+1\right)}$. The squared uniform minimax risks are of orders $u_\alpha$ and $u_\alpha+m^{-2\alpha}$ under independent and common designs, respectively.
If instead the score increments are bounded by $A\left\{\log\left(e/\left|t-s\right|\right)\right\}^{-\gamma}$ for $\gamma>0$, the term $n^{-1}$ in both rates becomes
\[
 n^{-1}\begin{cases}
  1,&\gamma>1/2,\\
  \left(\log\log n\right)^2,&\gamma=1/2,\\
  \left(\log n\right)^{1-2\gamma},&0<\gamma<1/2.
 \end{cases}
\]
\end{corollary}
Under the independent design, let $\widehat\mu_\infty$ be the exact fit in \eqref{eq:main-mean-fit} with
\begin{equation}\label{eq:uniform-mean-tuning}
 J_\infty\asymp\min\left\{\left(n_0m/\log\left(n_0\right)\right)^{1/\left(2\alpha+1\right)},\,n_0^{1/\left(2\alpha\right)}\right\}.
\end{equation}
Under Theorem~\ref{thm:uniform-mean} without the score condition, replace $n_0$ in the second term by $n_0/\log\left(n_0\right)$. For the logarithmic modulus, the subject contribution is of order $n^{-1}$ precisely when $\gamma>1/2$. Section~\ref{subsec:phase-transition} compares the sampling thresholds with and without H\"older regularity of the scores.

\subsection{Covariance estimation}

Two measurements from the same subject carry information about how that subject's deviations co-vary over time. A single squared measurement also contains the measurement-error variance. We therefore use distinct visits and ask when their product, taken after mapping both responses to the anchor, identifies the latent covariance.
{
\begin{assumption}[Covariance identification]\label{ass:pairs}
The anchored log is uniformly bounded by $B$ and satisfies $\left\|F\left(u,y\right)-F\left(v,y\right)\right\|\le L_F\left\|u-v\right\|$ on $\mathcal D\times\mathcal Y$. Let
$z_i\left(t\right)=\mathbb E\left\{F\left(q\left(t\right),Y\right)\mid X_i,T=t\right\}$. We assume
\begin{equation}\label{eq:main-pair-identification}
 \mathbb E\left\{z_i\left(s\right)z_i\left(t\right)^\top\right\}=C\left(s,t\right)
 \quad\text{for almost every }\left(s,t\right).
\end{equation}
\end{assumption}
By conditional independence, the left side of \eqref{eq:main-pair-identification} is the expected product from two distinct visits, as in sparse covariance smoothing \citep{YaoMullerWang2005,DaiLinMuller2021}. This identifies the operator because the diagonal has zero area. Recovering the kernel pointwise on the diagonal would require an additional condition such as continuity.
The tangent model \eqref{eq:main-tangent-model} gives the stronger conditional identity
\begin{equation}\label{eq:conditional-score}
 z_i\left(t\right)=W_i\left(t\right)\quad\text{almost surely for almost every }t .
\end{equation}
\par}
There are two ways to specify smoothness. One can constrain the covariance kernel itself, or require each subject's transported path to have bounded Sobolev energy on average. The path condition implies the kernel condition. With few visits per subject, these two classes can have different minimax rates.
{
\begin{assumption}[Kernel and path smoothness]\label{ass:cov}
Fix an orthonormal time basis $\left\{\phi_l\right\}$ and use one of the following conditions.

\noindent (i) The kernel coefficients satisfy the mixed Sobolev bound
\begin{equation}\label{eq:main-mixed-class}
 \sum_{k,l\geq1}\left(kl\right)^{2\beta}\left\|C_{kl}\right\|_F^2\leq M_C^2,
 \quad C_{kl}=\int\!\!\int
       \phi_k\left(s\right)C\left(s,t\right)\phi_l\left(t\right)\,ds\,dt.
\end{equation}
\noindent (ii) The conditional log identity \eqref{eq:conditional-score} holds, and the transported path coefficients $w_{il}=\int_0^1\phi_l\left(t\right)W_i\left(t\right)\,dt$ satisfy
 \begin{equation}\label{eq:path-Sobolev}
 \mathbb E\sum_{l\ge1} l^{2\beta_W}\left\|w_{il}\right\|^2\leq R_W^2,
 \end{equation}
\end{assumption}
We order the real Fourier basis by increasing frequency, starting with the constant function. Its elements are eigenfunctions of $-d^2/dt^2$, the Laplacian on the time circle, not the Laplace--Beltrami operator on the response manifold $\M$. The path bound implies
\eqref{eq:main-mixed-class} with $\beta=\beta_W$ and
$M_C=R_W^2$. Supplement~\ref{app:basis-extension} gives a Fourier example in which the converse fails and describes an interval wavelet basis for nonperiodic curves.
\par}
{
Under the independent design, the direct class $\mathcal P_{\alpha,\beta}^{\rm dir}$ satisfies Assumptions~\ref{ass:design}(i), \ref{ass:chart}, \ref{ass:mean}, \ref{ass:pairs} and \ref{ass:cov}(i). The path class $\mathcal Q_\beta$ has the same sampling, geometry and identification conditions. It satisfies Assumption~\ref{ass:cov}(ii) with $\beta_W=\beta$ and mean order $\alpha=\beta$.
\par}
{In Euclidean coordinates with the identity chart, $F\left(u,y\right)=y-u$. Independent additive measurement errors with conditional mean zero give the pair identity, and the two smoothness conditions apply directly to the kernel and to the underlying curves, respectively. The path condition bounds the same expected Sobolev energy as in \citet{CaiLiYuan2026CovarianceMinimax}.}
First take $\alpha=\beta$, so that fitting the mean costs at most the univariate rate $b_\beta$. On the direct class the question is whether estimating a kernel in two time arguments costs more than this. The pair estimator in Section~\ref{sec:proposed-method} makes the extra cost explicit.
\begin{theorem}[Covariance risk]
\label{thm:main-covariance}
On $\mathcal P_{\beta,\beta}^{\rm dir}$ under Assumption~\ref{ass:cov}(i), for $m\geq2$ and an independent mean estimate,
\begin{align*}
 \mathbb E\left\|\widehat C_J-C\right\|_{\HS}^2
 \leq c_2\left\{J^{-2\beta}+\frac1n+\frac J{nm}
 +\frac{J\log\left(J\right)}{nm\left(m-1\right)}
 +\mathbb E\left\|\widehat q-q\right\|_{L^2}^2\right\}.
\end{align*}
With the stated mean estimator and $J_H$ evaluated at the covariance fitting-group size,
\[
 \mathfrak R_C\left(n,m\right)\leq c_2\left\{n^{-1}+\left(a_{n,m}/n\right)^{2\beta/\left(2\beta+1\right)}\right\}.
\]
Under Assumption~\ref{ass:rich}, $\mathfrak R_C\left(n,m\right)\ge c_1 b_\beta\left(n,m\right)$ for the real Fourier basis and the interval wavelet basis of Supplement~\ref{app:basis-extension}.
\end{theorem}

The $1/n$ term comes from variation between curves. Pairs sharing a visit contribute a term of order $J/\left(nm\right)$, while the remaining pair variation grows with the number of retained coefficients, of order $J\log J$. For both bases in Theorem~\ref{thm:main-covariance}, the bounds match when $m\gtrsim\log n$.

Reordering an orthonormal basis changes the weights assigned to its coefficients in \eqref{eq:main-mixed-class} and hence can change the class over which the lower bound is taken. For $\beta=1$ and two visits per curve, Supplement~\ref{sec:reordered-basis} gives an orthonormal basis for which the worst-case risk of a simple estimator is $O\left\{\left(\log n/n\right)^{4/5}\right\}=o\left(n^{-2/3}\right)$.

On the periodic direct class, write $\mathfrak R_C^{\rm dir}$ for the risk in the real Fourier basis. For $\beta>1/4$ and bounded $m$, the logarithmic factor is necessary even with independent additive errors. The lower bound varies one sign at a time in a block of Fourier coefficients and compares the joint laws of a subject's visits. For a related upper bound in probability under additive errors, a directional moment condition and a low-order embedding assumption, see \citet{GuptaSriperumbudur2026}.
\begin{corollary}\label{cor:direct-sharp}
On the periodic direct class with a known mean or $\alpha\ge\beta$, for fixed $\beta>1/4$ and $m\ge2$,
\[
 \mathfrak R_C^{\rm dir}\asymp b_\beta\left(n,m\right)+
 \left\{\frac{\log\left(n\right)}{nm\left(m-1\right)}\right\}^{2\beta/\left(2\beta+1\right)}.
\]
Algorithm~\ref{alg:main-estimation} attains this rate for unrestricted rank.
The lower bound holds on a short geodesic with independent additive errors of density proportional to $\left(a^2-x^2\right)_+^4$ for fixed small $a>0$.
\end{corollary}

Once $m\gtrsim\log n$, the second term is of order at most $b_\beta\left(n,m\right)$. For $\beta\le1/4$, positive semidefiniteness and the trace bound from bounded observations remove the logarithmic factor even with two visits per curve.
\begin{theorem}\label{thm:direct-rough}
On the periodic direct class with a known mean or $\alpha\ge\beta$, for fixed $0<\beta\le1/4$ and $m\ge2$, $\mathfrak R_C^{\rm dir}\asymp b_\beta\left(n,m\right)$.
\end{theorem}
Fit the mean on an independent sample, then estimate each dyadic block of coefficients over a finite net of directions. Threshold its singular values and assemble the retained blocks in a symmetric matrix $A_K$ up to frequency $K$. Set
\begin{equation}\label{eq:dyadic-fit}
 \widehat C_{\rm dyad}=\Pi_{\mathcal P_K}A_K,\qquad
 \mathcal P_K=\left\{A=A^\top:A\succeq0,\ \tr A\le B^2\right\},
\end{equation}
where $\Pi$ denotes Frobenius projection.
\begin{corollary}\label{cor:path-sharp}
On $\mathcal Q_\beta$, $\widehat C_{\rm dyad}$ has squared risk $O\left\{b_\beta\left(n,m\right)\right\}$ for fixed $\beta>0$ and $m\ge2$. This rate is minimax for both bases in Theorem~\ref{thm:main-covariance} under Assumption~\ref{ass:rich}.
\end{corollary}

With two visits per curve in the Fourier model, imposing smoothness $\beta>1/4$ on paths removes the logarithmic cost of imposing it only on the kernel. At $\beta=1/4$ both classes have squared risk of order $n^{-1}+\left(nm\right)^{-1/3}$. In the additive-error path model of \citet{CaiLiYuan2026CovarianceMinimax}, upper and lower bounds under fourth-moment conditions leave a logarithmic gap. Here the path result uses bounded transported observations. The dyadic estimate uses directional nets of exponential size on the unrestricted class. We return below to a computationally simpler fit for fixed rank.

What if the mean is rougher than the covariance? Both logs in a pair depend on the fitted mean, so error in that mean can dominate the covariance risk. The correction uses third derivatives of the loss $\ell$ and second derivatives of the transported log $F$ with respect to the center. Both vanish in affine Euclidean coordinates.
{
\begin{assumption}\label{ass:rough}
The third coordinate derivatives of $\ell\left(u,y\right)$ and the second derivatives of $F\left(u,y\right)$ with respect to $u$ exist and are uniformly bounded on $\mathcal D\times\mathcal Y$.
\end{assumption}
\par}
Let $a=\min\left(\alpha,1\right)$ and suppose the loss and anchored log have bounded center derivatives through orders $2r+1$ and $2r$, respectively. Correcting the estimated mean to order $r$ with independent samples adds $O_r\left(\left(nm\right)^{-2ra/\left(r+a\right)}\right)$ to squared risk. For $\beta/\left(2\beta+1\right)<\alpha<\beta$ the known-center rate therefore holds for all $m\ge2$ if $r>a\beta/\left\{a\left(2\beta+1\right)-\beta\right\}$. Under Assumption~\ref{ass:rough}, $r=1$ suffices when $\alpha\ge\beta/\left(\beta+1\right)$.

On a smooth patch with a plane of nonzero sectional curvature, a constant rank-one covariance gives a lower bound $c_g\left(nm\right)^{-4\alpha/\left(2\alpha+1\right)}$ for $0<\alpha\le1$ (Proposition~\ref{prop:rough-mean-constant-C}).

For a rough mean let $A_b$ and $s_b$ be the marginal Hessian and score at a preliminary center $p_b$ in a fine interval. The correction $A_b^{-1}s_b$ estimates the displacement of that center. Multiplication by $w_b=\det A_b$ replaces the inverse by the polynomial $\operatorname{adj}\left(A_b\right)s_b$, which can be estimated from $d$ independent groups even when few visits fall in the interval.

Only one member of an observed pair needs this correction. Form a pair matrix with a determinant-weighted corrected log on the left and an uncorrected log on the right. A separate estimate of the weighted Fourier Gram matrix removes the weight. Denote the result by $\widehat U$, using a separate time resolution for each right frequency band, and denote the ordinary pair matrix by $\widehat V$. With $\mathcal T_L$ retaining indices $kl\le L$, use the positive trace-ball projection of
\begin{equation}\label{eq:one-sided-fit}
 \widehat C_{\rm corr}^{\,0}
 =\mathcal T_L\left\{\widehat U+\widehat U^*-\left(\widehat V+\widehat V^*\right)/2\right\}.
\end{equation}
Each log in the ordinary pair contributes a term linear in the preliminary mean error. The one-sided correction in $\widehat U$ removes the term from the left log, and its adjoint removes the term from the right. Subtracting the symmetrized ordinary pair cancels the remaining linear terms. Denote the projected estimate by $\widehat C_{\rm corr}$. The proof of Theorem~\ref{thm:rough-one} in the supplement gives the frequency cutoffs and the construction of the corrected moments, Gram matrix and final pairs on separate groups of subjects. The fit returns zero if any group would be empty.

Let $N=nm$ and $d\ge2$. Use the real Fourier basis in Assumption~\ref{ass:cov}(i) for Theorem~\ref{thm:rough-one}. For Corollary~\ref{cor:rough-constant} only $\phi_1=1$ is needed. For the lower bounds take a manifold of constant nonzero sectional curvature with the ball in Assumption~\ref{ass:rich} centered at the anchor.

Put
$t_d=2\alpha\left(d+1\right)/\left(d+2\alpha+\alpha/\beta\right).$

\begin{theorem}[Covariance with a rough mean]\label{thm:rough-one}
On $\mathcal P_{\alpha,\beta}^{\rm dir}$ under Assumption~\ref{ass:rough}, for \mbox{$0<\alpha<\beta/\left(2\beta+1\right)$} and all $m\ge2$, $\mathfrak R_C\lesssim n^{-1}+N^{-t_d}$. On a {manifold of constant nonzero sectional curvature},
\[
 \mathfrak R_C\asymp_g n^{-1}+N^{-t_d}
 \quad\text{if }d=2\text{ or if }d\ge3\text{ and }
 \left(d-2\right)\left(1-\alpha/\beta\right)\le 6d\alpha .
\]
At $\alpha=\beta/\left(2\beta+1\right)$, $\beta>1/4$ and bounded $m$, the direct-class risk is of order
\[
 \left\{\log\left(n\right)/N\right\}^{2\beta/\left(2\beta+1\right)}.
\]
\end{theorem}
For example, on these constant-curvature manifolds at $\alpha=1/10$ and $\beta=1$ the two-dimensional risk is $n^{-1}+N^{-6/23}$ and the three-dimensional risk is $n^{-1}+N^{-8/33}$. To attain these rates the fit corrects low time frequencies most accurately. The upper bound accounts separately for subjects and for visits; extra visits cannot reduce the subject term $n^{-1}$. The lower construction changes a rank-one kernel on disjoint time intervals. A time-constant kernel gives a different result.

\begin{corollary}\label{cor:rough-constant}
On a time-constant covariance subclass under Assumption~\ref{ass:rough}, for $0<\alpha<1/2$ and all $m\ge2$, put $t_d^0=2\alpha\left(d+1\right)/\left(d+2\alpha\right)$. Then \mbox{$\mathfrak R_C\lesssim n^{-1}+N^{-t_d^0}$}. On {manifolds of constant nonzero sectional curvature} this order is minimax if $d=2$, or if $d\ge3$ and $\alpha\ge\left(d-2\right)/\left(6d\right)$. The same orders hold for a compatible positive eigenvalue or a direction at a fixed positive gap.
\end{corollary}
The constant-kernel fit uses only the constant time coefficient in \eqref{eq:one-sided-fit}. The between-subject term persists even when each trajectory is densely observed.

On a surface of constant nonzero Gaussian curvature, the risk has the known-center order for $\alpha>\beta/\left(2\beta+1\right)$ and a slower sparse-sample rate for $\alpha<\beta/\left(2\beta+1\right)$. In dimension three with $\beta=1$, Theorem~\ref{thm:rough-one} gives matching bounds for $1/19\le\alpha<1/3$.

The lower bounds use conditional laws that vary by a fixed amount over shrinking time intervals. Restricting this variation also constrains the mean. For example, if $\sup_x\left\|Q_{x,t}-Q_{x,s}\right\|_{\rm TV}\le L\left|t-s\right|^\vartheta$, then
$\left\|q\left(t\right)-q\left(s\right)\right\|\le\left(2GL/\kappa\right)\left|t-s\right|^\vartheta$.
This follows by strong monotonicity of the marginal score.

In the tangent model \eqref{eq:main-tangent-model}, transport each error to the anchor. Suppose its conditional law depends only on $W\left(t\right)$ and is Lipschitz in $W\left(t\right)$ in total variation. On a smooth regular neighborhood, we estimate the derivative of the pair moment to correct for the unknown mean. For $0<\alpha<1/2$ and $\beta\ge\alpha+1/4$, the additional term in the upper bound is $O\left(N^{-4\alpha/\left(1+2\alpha\right)}\right)$. For $0<\alpha<1/4$, a constant covariance on a manifold of constant nonzero sectional curvature gives a lower bound of order $N^{-8\alpha/\left(1+4\alpha\right)}$ when the error law is unknown (Section~\ref{sec:tangent-noise} of the supplement).

We return to the case of a known mean or $\alpha\ge\beta$. If the covariance has fixed rank, must we recover each eigenfunction to estimate the kernel? A weak component contributes little to covariance loss even if its direction is poorly estimated. The ridge fit in Section~\ref{sec:proposed-method} can attain the univariate rate without a lower bound on the positive eigenvalues. Take a fixed rank budget $R\ge1$ in $\mathcal P^{\rm dir}_{\alpha,\beta}$.
\begin{theorem}\label{thm:rank-budget-aggregation}\label{robust:thm:marginfree}
On the fixed-rank subclass of $\mathcal P^{\rm dir}_{\alpha,\beta}$ with $m\ge2$, Algorithm~\ref{alg:main-estimation} satisfies
\[
 \sup_{\operatorname{rank}\left(C\right)\le R}\E\left\|\widehat C-C\right\|_{\HS}^2
 \lesssim_R b_\beta\left(n,m\right)+b_\alpha\left(n,m\right).
\]
For $\alpha\ge\beta$ and under Assumption~\ref{ass:rich}, the rate is minimax for both bases in Theorem~\ref{thm:main-covariance}. For unrestricted rank, Algorithm~1 retains the direct upper bound, including the mean error.
\end{theorem}

For a mean at least as smooth as the covariance, the sampling term reaches the between-subject term at $m\asymp n^{1/\left(2\beta\right)}$.
Conditional on the fitted mean, the validation target is the expected outer product of the two transported logs at distinct visits, both based at that fit. For this target, validation over a fixed number of candidates adds $O\left(n^{-1}\right)$ to the best candidate risk. For the true covariance $C$, the bound is a constant times the best candidate risk plus $O\left\{b_\alpha\left(n,m\right)\right\}$ for estimating the mean (Lemma~\ref{prop:anchor-aggregation}). Averaging the four fits preserves this bound.

\subsection{Eigenvalues and eigenspaces}

How many visits per subject suffice to estimate the variance explained by a principal component? With a known mean and covariance smoothness $\beta\ge1/4$, two measurements per subject at independent observation times suffice to estimate a fixed positive eigenvalue with squared risk of order $n^{-1}$ under Corollary~\ref{cor:main-levels}. Recovering the leading subspace at the same rate, even with a fixed boundary gap, requires $m\gtrsim n^{1/\left(2\beta\right)}$. An eigenvalue measures variation along a component. Estimating its eigenfunction also requires recovering its shape over time and distinguishing it from neighboring components \citep{HallMullerWang2006}.

Throughout this subsection the observation times are independent and uniform, with $m\ge2$. We begin on the periodic direct covariance class. A gap at the boundary identifies a leading subspace even if eigenvalues within it coincide.
\begin{assumption}\label{ass:gap}
(i) For the leading space, $K$ is fixed, $\lambda_K-\lambda_{K+1}\ge\delta>0$, and the center is known or $\alpha\ge\beta$. Under Assumption~\ref{ass:rich}, the radii allow $K$ separated modes, smooth perturbations of the boundary mode and rotations of two modes across the gap.

\noindent (ii) For an individual eigenfunction under uniform loss, the center is known, $\beta>1/2$, and a fixed simple eigenvalue $\lambda_j\ge a>0$ is separated from each neighbor by at least $\delta$ (from the second eigenvalue for $j=1$). The class contains a geodesic finite-rank family with periodic Sobolev perturbations of that direction.
\end{assumption}
\begin{corollary}\label{cor:main-fixed-space}
Under Assumption~\ref{ass:gap}(i), $\mathfrak R_{P_K}\asymp_{K,\delta} b_\beta\left(n,m\right)$.
\end{corollary}

For a specified direction, the pair estimator of the covariance action at resolution $J$ has variance of order $1/n+J/\left(nm\right)$. This avoids the logarithmic cost of estimating all the covariance coefficients. The same fixed-gap rate holds for the rank-one projector of an interior eigenfunction when both adjacent gaps are bounded below. Recovering the eigenfunction uniformly in time requires the additional smoothness in Assumption~\ref{ass:gap}(ii).
\begin{theorem}
\label{thm:uniform-eigenfunction}
Under Assumption~\ref{ass:gap}(ii), the continuous unit eigenfunction satisfies
\[
 \inf_{\widehat f}\sup_P\E_P\min_{\sigma=\pm1}
 \left\|\widehat f-\sigma f_j\right\|_\infty^2
 \asymp n^{-1}+\left\{\log\left(n\right)/\left(nm\right)\right\}^{\left(2\beta-1\right)/\left(2\beta\right)} .
\]
\end{theorem}
Write $v_\beta$ for this risk. Its exponent reflects the cost of controlling pointwise error under a periodic Sobolev bound. With an estimated mean, the same upper rate holds for $\alpha\ge\beta$ under the H\"older score condition in Assumption~\ref{ass:score} (Corollary~\ref{cor:uniform-direction-estimated-center}). For uniform bounds on growing-index eigenfunctions and for common-grid rates in Euclidean models, see \citet{ZhouWeiYao2025} and \citet{HolzmannWilk2026}, respectively.

Projecting onto a preliminary subspace affects the leading eigenvalues only to second order in the subspace error. With a known mean, estimating the covariance within that subspace gives squared eigenvalue error of order at most $n^{-1}+b_\beta\left(n,m\right)^2$ (Corollary~\ref{cor:ritz-eigenvalues}). Estimating the energy in the omitted frequencies improves this bound. The resulting quadratic-functional term \citep{BickelRitov1988} gives $q_\beta=n^{-1}+\left(nm\right)^{-8\beta/\left(4\beta+1\right)}$.
\begin{assumption}\label{ass:levels}
Take a fixed $K$ with $\lambda_K\ge a>0$, allowing ties. The direct class contains fixed background modes, localized Sobolev bumps of a boundary mode, rank-one energy perturbations, and rotations of eigenfunctions with neighboring positive eigenvalues with slack in its radii. We allow a known center or Euclidean coordinates with $F\left(u,y\right)=y-u$. Otherwise the unknown intrinsic center satisfies $\min\left(\alpha,1\right)>\min\left\{1/2,4\beta/\left(4\beta+1\right)\right\}$ on a smooth chart where the loss and anchored log have bounded center derivatives through orders $2r+1$ and $2r$, respectively, for each fixed correction order $r$ used.
\end{assumption}
\begin{corollary}[Eigenvalues and subspaces]\label{cor:main-levels}
Under Assumption~\ref{ass:levels} on the periodic direct class, the minimax expected maximum squared error for $\lambda_1,\ldots,\lambda_K$ is of order $q_\beta$. For boundary gap at least $\delta$, $0<\delta\le\delta_0$ with fixed feasible $\delta_0$, the minimax squared projector risk is of order $1\wedge\left(b_\beta+q_\beta/\delta^2\right)$.
\end{corollary}
In the projector risk, $b_\beta$ is the cost of recovering the shapes of the eigenfunctions, while $q_\beta/\delta^2$ measures the cost of distinguishing components on opposite sides of the boundary. For an individual interior direction both adjacent gaps matter (Theorem~\ref{thm:positive-shrinking-gap}).

\noindent\textit{When the intrinsic mean must be estimated.}\enspace
On a curved manifold, shifting the mean changes the transported log of each observation. A first-order change in covariance can then affect an eigenvalue whose estimation error would otherwise be small. A shrinking boundary gap can amplify that change for the leading subspace.
\begin{assumption}\label{ass:nonflat}
Suppose $0<\beta\le\alpha\le1/2$,
$m=n^{\gamma+o\left(1\right)}$ and \mbox{$\delta=n^{-\kappa+o\left(1\right)}$}. The support contains a small ball in a smooth regular neighborhood. At an interior point of the ball, some tangent two-plane has nonzero sectional curvature. The class allows finite conditional channels with unrestricted time dependence on that ball, two disjoint time intervals for the active modes, and slack for fixed background modes and the prescribed boundary gap.
\end{assumption}
\noindent Let $
 b_* =\min\left\{1,2\beta\left(1+\gamma\right)/\left(2\beta+1\right)\right\},
 e_* =\min\left\{1,8\beta\left(1+\gamma\right)/\left(4\beta+1\right),
                    2\alpha\left(1+\gamma\right)\right\}.$
\begin{corollary}\label{cor:main-rough-spectrum}
On the periodic direct class under Assumption~\ref{ass:nonflat}, the risks for a positive eigenvalue and the leading projector are, respectively,
\[
 n^{-e_*+o\left(1\right)}\qquad\text{and}\qquad
 n^{-\max\left(0,\min\left\{b_*,e_*-2\kappa\right\}\right)+o\left(1\right)}.
\]
\end{corollary}
The term $2\alpha\left(1+\gamma\right)$ in $e_*$ is the contribution from estimating the intrinsic mean. For example, take $\alpha=\beta=1/4$, bounded $m\ge2$ and $\delta=n^{-1/5}$. The table gives the exponents $p$ in squared risk $n^{-p+o\left(1\right)}$.
\begin{center}
\begin{tabular}{@{}lcccc@{}}\toprule
 & Mean & Whole covariance & Positive eigenvalue & Leading projector\\
\midrule
Affine patch & $1/3$ & $1/3$ & $1$ & $1/3$\\
Nonflat patch & $1/3$ & $1/3$ & $1/2$ & $1/10$\\
\bottomrule\end{tabular}
\end{center}
The mean and whole covariance retain their exponents, yet the eigenvalue risk slows from $n^{-1+o\left(1\right)}$ to $n^{-1/2+o\left(1\right)}$. The shrinking gap reduces the projector exponent further, to $1/10$. The whole-covariance rate alone therefore does not determine the cost of estimating these spectral targets.

\noindent\textit{Components of increasing index.}\enspace
Later eigenvalues are smaller and often closer together. A general perturbation bound shows how gaps amplify the covariance error. Write $P^{\left(j\right)}$ for the rank-one projector of a simple eigenvalue, $g_j$ for its distance to the rest of the spectrum (zero at a tie), and $\Delta_J=\lambda_J-\lambda_{J+1}$. Use the ordered eigenvalues and projectors of a positive covariance estimate with $V=\E\left\|\widehat C-C\right\|_{\HS}^2$.
\begin{proposition}\label{prop:growing-upper}
For any positive covariance estimate with squared Hilbert--Schmidt risk $V$ and every finite $J$, including $J=J_n\to\infty$,
\[
\begin{gathered}
\sum_{j\le J}\E\left|\widehat\lambda_j-\lambda_j\right|^2\le V,~
 \sum_{\substack{j\le J\\g_j>0}}g_j^2\E\left\|\widehat P^{\left(j\right)}-P^{\left(j\right)}\right\|_{\HS}^2\le8V,~
 \E\left\|\widehat P_J-P_J\right\|_{\HS}^2\le 2J\wedge \left(4V/\Delta_J^2\right)
\end{gathered}
\]
when $\Delta_J>0$ in the last inequality. Estimated ties may be resolved by any measurable orthonormal basis.
\end{proposition}

For example, $g_j\gtrsim j^{-a-1}$ yields simultaneous consistency of all labelled directions through $J$ in mean squared maximum loss if $J^{2a+2}V\to0$. The covariance bound in Theorem~\ref{thm:curvature-covariance-risk} places the contribution of the estimated center inside $V$. A small eigengap magnifies the geometric centering error as well as the sampling error.

To separate the cost of distinguishing neighboring components from that of estimating their shapes, we consider a local family with a known reference spectrum, cosine basis and perturbation bands. Since $J\lambda_J\le\tr C\le B^2$, the eigenvalues must decrease as the index grows. Use a known center, a fixed unit direction in the anchor frame, and the orthonormal cosines $c_k\left(t\right)=\sqrt2\cos\left(2\pi kt\right)$ and sines $s_l\left(t\right)=\sqrt2\sin\left(2\pi lt\right)$. For $J\ge4$ put $I=\left\{\left\lfloor J/2\right\rfloor+1,\ldots,J\right\}$ and $I'=\left\{J+1,\ldots,J+\left\lfloor J/2\right\rfloor\right\}$. Write $\ell_k=L_0 k^{-a}$, with $\beta>1/2$, $a>2\beta+1$ and fixed sufficiently small $L_0>0$.

Along the specified direction the transported trajectory is
\begin{equation}\label{eq:growing-model}
 W\left(t\right)=\sum_{k\ge1}\sqrt{\ell_k}\, A_k\xi_k\left\{c_k\left(t\right)+u_k\left(t\right)\right\}.
\end{equation}
The terms $u_k$ change the shapes of the cosine functions. They vanish off $I$ and are sine series of Sobolev order $\beta$ on $I$. The coefficients $h_{kl}$ correlate signs on opposite sides of index $J$. For each subject independently, the signs have density $1+\sum_{k\in I,l\in I'}h_{kl}\xi_k\xi_l$ relative to independent fair signs. The amplitudes $1/2\le A_k\le2$ are independent of the signs and each other and equal one outside $I\cup I'$. Visits satisfy the conditional log identity \eqref{eq:conditional-score}. For $\beta\le\tau\le\left(a-1\right)/2$ define
\[
 \eta=\frac{1+\left(m\ell_J\right)^{-1}}{\sqrt n},\quad
 N_*=\frac{nm\ell_J}{1+\left(m\ell_J\right)^{-1}},\quad
 K_*=\left\lceil \left(J^{2\tau}N_*\right)^{1/\left(2\beta+1\right)}\right\rceil,\quad
 v_J=K_*/N_*.
\]
\begin{assumption}\label{ass:growing}
Use fixed radii $\left\|u_k\right\|_\infty\le C$ and $\left\|u_k\right\|_{H^\beta}\le C J^\tau$. Let $U$ have columns equal to their sine coefficients. For a small fixed $c>0$ impose
\[
 \max \left|h_{kl}\right|\le cJ^{-2}\sqrt\eta,\qquad
 \left\|U\right\|_{\op}\le cJ^{-1}\sqrt\eta,\qquad
 \max_k\left|\E A_k^2-1\right|\le cJ^{-1}\sqrt\eta .
\]
The design satisfies $J^4\eta\le c_0$, $J^3v_J\le c_0\eta$ and $K_*\le C_0\sqrt{N_*}$ for fixed $C_0$ and sufficiently small $c_0$.
\end{assumption}

On a single short geodesic the log coordinates in \eqref{eq:growing-model} give a scalar functional model. For example, when $\beta=\tau=1$, $a=4$ and $m=2$, the sampling conditions hold for $J=\left\lfloor n^\xi\right\rfloor$ with $0<\xi<1/30$ and large $n$.
\begin{theorem}[Growing spectral indices]\label{thm:growing-full}
Under \eqref{eq:growing-model} and Assumption~\ref{ass:growing}, the minimax squared risks under the independent design are
\[
 \mathfrak R_{\lambda_J}\asymp\ell_J^2\eta^2,\qquad
 \mathfrak R_{P^{\left(J\right)}}\asymp J^2\eta^2+v_J,\qquad
 \frac{\mathfrak R_{P_J}}{2J}\asymp J\log\left(J\right)\eta^2+v_J .
\]
The constants are uniform in $J,n,m$. The lower bounds also apply to the full bounded path class containing this family.
\end{theorem}

Rotating two leading eigenfunctions within their span changes each direction but leaves the leading subspace unchanged. Estimating an individual direction requires separating neighboring eigenvalues. Among these rotations, only those across the boundary of the leading subspace affect its projector. Summing their contributions over pairs of modes gives $J\log\left(J\right)$ after division by $2J$. The common term $v_J$ measures the cost of recovering the shapes $u_k$ outside the cosine span.

The powers in both terms agree with those in Theorems~3.1--3.4 of \citet{YanYao2026FPCA} at the same spectral decay and approximation orders. Here they are matched expected risks on the bounded family \eqref{eq:growing-model}. The Euclidean results use a broader approximation class and probabilistic loss bounds. On the full manifold class Proposition~\ref{prop:growing-upper} gives simultaneous upper bounds, including the geometric contribution from fitting a center.

A bounded trajectory can have a high-frequency component that is absent in most subjects but appreciable when present. Dense observation locates that component within a trajectory, but only subjects carrying it contribute information about its direction. To quantify this effect, we now allow such rare components under the following decay and sampling conditions.
\begin{assumption}\label{ass:dense}
On $\mathcal P_{\alpha,\beta}^{\rm dir}$ with the real Fourier basis, assume $\lambda_j\asymp j^{-a}$ and \mbox{$\lambda_j-\lambda_{j+1}\asymp j^{-a-1}$} for all $j$, with $a>\max\left\{1,2\beta+1/2\right\}$. The constants and support admit small single-geodesic Fourier modes. Let $K$ grow with $K^{3a+2}=o\left(n\right)$, use $L\gtrsim\left(nK^a\right)^{1/\left(2\beta\right)}$ time frequencies and take $m\gtrsim L\vee K^a$. For an unknown intrinsic center also require $m\gtrsim n^{1/\left(2\alpha\right)}$.
\end{assumption}
\begin{theorem}[Dense sampling]\label{thm:dense-full}
Under Assumption~\ref{ass:dense}, for $j\asymp K$, $j\le K$,
\[
\begin{gathered}
\mathfrak R_{\lambda_j}\asymp K^{-a}/n,~
 \mathfrak R_{P^{\left(j\right)}}\asymp\mathfrak R_{P_K}\asymp K^{a+2}/n,~
 \inf_{\left(\widehat P^{\left(j\right)}\right)_{j=1}^K}\sup_P
 \E\sum_{j\le K}\left\|\widehat P^{\left(j\right)}-P^{\left(j\right)}\right\|_{\HS}^2
 \asymp K^{a+3}/n .
\end{gathered}
\]
The leading-subspace risk divided by $2K$ is of order $K^{a+1}/n$.
\end{theorem}
In the lower-bound family, a subject carries one random pair of adjacent modes. A pair at level $\lambda_j$ occurs with probability of order $\lambda_j$, so only about $n\lambda_j$ subjects inform its rotation. This accounts for the factor $1/\lambda_j$ relative to bounded standardized scores.

\noindent\textit{Estimators attaining the spectral bounds.}\enspace
For the uniform eigenfunction bound in Theorem~\ref{thm:uniform-eigenfunction}, estimate the covariance action on a preliminary direction using independent subjects at resolution $J\asymp\min\left\{\left(nm/\log n\right)^{1/\left(2\beta\right)},n^{1/\left(2\beta-1\right)}\right\}$. Clip the estimate pointwise to a fixed ball containing $\lambda_j f_j\left(t\right)$. Normalize the clipped function $\widehat g$ as follows, with a fixed smooth unit function $f_0$ as fallback.
\begin{equation}\label{eq:uniform-action-fit}
 \widehat f_j=\begin{cases}
 \widehat g/\left\|\widehat g\right\|_2,&\left\|\widehat g\right\|_2\ge a/2,\\
 f_0,&\text{otherwise}.
 \end{cases}
\end{equation}

For the eigenvalues and subspace in Corollary~\ref{cor:main-levels}, let $\widehat U$ span the selected low-frequency block. Using independent subjects, we estimate the compression of $C$ to this subspace by $\widehat A$ and the positive part of the omitted energy by $\widehat G$. The corrected estimates are the clipped leading positive eigenvalues of
\begin{equation}\label{eq:fit-energy}
 \begin{pmatrix}\widehat A&\widehat G^{1/2}\\\widehat G^{1/2}&0\end{pmatrix}.
\end{equation}
For the subspace estimate, an independent group estimates the omitted action on each top block vector. Denote the reconstructed vectors by $\widehat w_j$ and put
\begin{equation}\label{eq:fit-subspace}
 \widehat P_K^{\,E}=\operatorname{Proj}\operatorname{span}\left\{\widehat w_1,\ldots,\widehat w_K\right\}.
\end{equation}
The resolution, spectral selection and fallback rule are specified in Supplement~\ref{app:positive-shrinking-gap}.

In the local model of Theorem~\ref{thm:growing-full}, estimate a coefficient $\widehat c\left(f,b\right)$ by averaging $f\left(T\right)Z$ over the first half of each subject's visits and $b\left(T\right)Z$ over the second, where $Z$ is the observed log coordinate. Average the products of these two means across subjects. Let $D$ denote the reference cosine covariance with eigenvalues $\ell_k$. For the specified target let $P_0$ be its projector at $D$, $L_D$ its linear perturbation and $\Pi_r$ the nearest rank-$r$ projector. Use
\begin{equation}\label{eq:fit-spectrum}
 \widehat\lambda_J=\widehat c\left(c_J,c_J\right),\qquad
 \widehat P=\Pi_r\left\{P_0+L_D\left(\widehat E\right)\right\}.
\end{equation}
For $\widehat E$ use the estimated cross-band cosine coefficients and coefficients from $k\in I$ to sines through $K_*$, filling their transposes. All other off-diagonal entries are zero. Diagonal entries do not enter $L_D$.

For the dense-sampling bound in Theorem~\ref{thm:dense-full}, fit the square Fourier coefficient matrix $\widehat C_L$. Estimate an unknown center on separate subjects. Within each covariance subject, split the visits in two and average the first $L$ Fourier scores of the transported responses in each half. Average the symmetrized outer products of the two score vectors over subjects and take the ordered eigenvalues and projectors of the resulting matrix.

\subsection{How geometry changes risk}\label{subsec:main-geometry}

Several of the minimax rates above coincide with their Euclidean
counterparts. We show that this agreement can conceal opposite
effects of curvature. In the following experiment, moving from the
plane to the sphere makes the mean curve harder to estimate and the
covariance easier, even though the data carry exactly the same information.

At each visit we observe one of three fixed points on a surface of
constant sectional curvature $\mathcal K$. Place $y_1,y_2,y_3$ at
distance $r$ from $o$ along geodesics with initial angles
$0,2\pi/3,4\pi/3$ measured from $e_1$. Choose $r$ within a regular
convex normal neighborhood, with $r\sqrt{\mathcal K}<\pi/2$ for
positive curvature.

Let $z=\theta(t)$ describe the population preference for $y_1$ at
time $t$. The marginal probabilities of $y_1,y_2,y_3$ are
\[
 \left(\frac{1+z}{3},\ \frac{2-z}{6},\ \frac{2-z}{6}\right).
\]
At $z=0$ the vertices are equally likely and the Fr\'echet mean is $o$.
Increasing $z$ draws the mean toward $y_1$. Write $g_{\mathcal K}(z)$
for its signed distance from $o$, positive toward $y_1$.

Individual preferences vary around this population average.
Subject $i$ has a random amplitude $S_i$ shared by all visits, with
\[
 \Pr(Y=y_1\mid S_i,T=t)=\frac{1+z}{3}(1+\gamma S_i).
\]
The other two vertices split the remaining probability equally.
A subject with positive $S_i$ is more likely than average to visit
$y_1$ at every time. The $S_i$ are iid, independent of the visit
times, with mean zero, unit variance and a fixed density whose square
root is smooth and compactly supported. Given $S_i$ and the times,
visits are independent. Take $\gamma>0$ small enough to keep all
probabilities bounded away from zero.

\begin{figure}[!htb]
\centering
\includegraphics[width=.95\linewidth]{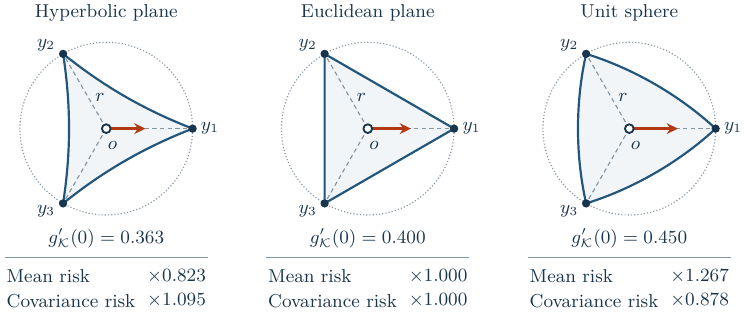}
\caption{Transferring probability from $y_2$ and $y_3$
to $y_1$. The three triangles are drawn in normal coordinates at $o$,
with $\mathcal K=-1,0,1$ from left to right. The dashed radii have
length $r=0.8$ and the solid sides are geodesics. Arrows show the
initial velocity $g'_{\mathcal K}(0)e_1$ of the mean on a common scale.
The rows give the leading minimax risk ratios relative to the plane
in Theorem~\ref{thm:functional-covariance-geometry}.}
\label{fig:three-point-geometry}
\end{figure}

We can give each subject the same visit times and vertex labels in all
three geometries. Each observed point reveals its label, so the
information about $\theta$ is identical. Figure~\ref{fig:three-point-geometry}
shows what changes when we transfer equal amounts of probability
from $y_2$ and $y_3$ to $y_1$.

The mean moves fastest on the sphere and slowest on the hyperbolic
plane. Reading down each column, we see that the longest arrow goes
with the largest mean risk and the smallest covariance risk.

Consider first the mean. With $h=h_{\mathcal K}(r)$ as in
Section~\ref{subsec:geometric-notation}, the expected Fr\'echet Hessian
at equal weights is $(1+h)I_2/2$. Differentiating the mean equation gives
$g'_{\mathcal K}(0)=r/(1+h)$. On the sphere $h<1$, so the objective
is flatter and the mean more sensitive to a change in the weights.
Raising $z$ from zero to $0.03$ adds one percentage point to the
probability of $y_1$ and takes half a percentage point from each of the
other two. At $r=0.8$ the mean then travels, to first order, $0.0120$
on the plane and $0.0135$ on the unit sphere.

This extra motion also explains the lower covariance risk.
Of the three logs based at the mean and transported to $o$, the first
is $\{r-g_{\mathcal K}(z)\}e_1$. The other two have the same first
coordinate $v$ by symmetry. The weighted sum of the logs vanishes, so
\[
 (1+z)\{r-g_{\mathcal K}(z)\}+(2-z)v=0.
\]
For subject $i$ the weight of $y_1$ differs from its population value
by $\gamma S_i(1+z)/3$. Multiplying this difference by
$r-g_{\mathcal K}(z)-v$ and eliminating $v$ gives the first coordinate
of the latent deviation in \eqref{eq:conditional-score}. Hence
\[
 W_i(t)=S_i f_{\mathcal K}(z)e_1,\qquad
 f_{\mathcal K}(z)=\gamma(1+z)\frac{r-g_{\mathcal K}(z)}{2-z}.
\]
As $z$ increases, the factor $1+z$ widens the differences in preference
between subjects. At the same time the distance from the mean to $y_1$
shrinks. The two effects enter the slope as
\[
 f'_{\mathcal K}(0)=\frac{\gamma r}{2}
       -\frac{\gamma(1-h)}4\,g'_{\mathcal K}(0).
\]
The first term is the slope on the plane. The second shows how much
the extra motion of the mean on the sphere reduces that slope.

Since $\E S_i^2=1$, the covariance kernel along $e_1$ is
$f_{\mathcal K}(\theta(s))f_{\mathcal K}(\theta(t))$. At
$\theta\equiv0$ the three kernels coincide since
$f_{\mathcal K}(0)=\gamma r/2$ in every geometry. It is the smaller
slope on the sphere that makes the covariance less sensitive to
errors in $\theta$.

Let $\theta$ range over the intersection of fixed periodic H\"older and
Sobolev balls of order $0<\beta\le1$, with $\|\theta\|_\infty\le\epsilon$.
Write $R_{\mathcal K}^\mu$ and $R_{\mathcal K}^C$ for the minimax risks
under $d_2^2$ and squared Hilbert--Schmidt loss in the anchor frame,
respectively. Subscript $0$ denotes the plane.

\begin{theorem}[Mean and covariance in the same experiment]\label{thm:functional-covariance-geometry}
Put $h=h_{\mathcal K}(r)$ as in Section~\ref{subsec:geometric-notation}.
Under either design in Assumption~\ref{ass:design}, as $\epsilon\downarrow0$ uniformly in $n$ and $m\ge2$,
\[
 \frac{R_{\mathcal K}^\mu}{R_0^\mu}
 =\left(\frac{2}{1+h}\right)^2\{1+O(\epsilon)\},\qquad
 \frac{R_{\mathcal K}^C}{R_0^C}
 =\left(\frac{1+3h}{2(1+h)}\right)^2\{1+O(\epsilon)\}.
\]
For fixed sufficiently small $\epsilon>0$ the two flat risks satisfy
\[
 R_0^\mu\asymp R_0^C\asymp
 \begin{cases}
 n^{-1}+(nm)^{-2\beta/(2\beta+1)},&\text{independent uniform times},\\
 n^{-1}+m^{-2\beta},&\text{a common quasiuniform grid}.
 \end{cases}
\]
\end{theorem}

The data distinguish nearby preference curves equally well in every
geometry. The leading risk ratios are therefore the squared relative
slopes $\{g'_{\mathcal K}(0)/g'_0(0)\}^2$ and
$\{f'_{\mathcal K}(0)/f'_0(0)\}^2$. At $r=0.8$ the unit sphere raises
mean risk by nearly $27\%$ and lowers covariance risk by about $12\%$
relative to the plane. Both effects reverse on the hyperbolic plane.

The covariance comparison depends on how preferences vary with $z$.
Replacing the random part of the probability of $y_1$ by
$\gamma S_i(1-z)/3$ leaves the mean unchanged but reverses the sign of
the first term in $f'_{\mathcal K}(0)$. On the sphere the extra motion
of the mean now reinforces the decline in spread, making covariance
harder to estimate than on the plane.

The same three vertices let us separate the amount of variation
between subjects from its distribution over time. All the transported
latent paths are multiples of a single function. The only positive
eigenvalue and its unit eigenfunction are
\[
 \lambda_{\mathcal K}=\|f_{\mathcal K}\circ\theta\|_2^2,\qquad
 \phi_{\mathcal K}(t)=
 \frac{f_{\mathcal K}(\theta(t))}{\|f_{\mathcal K}\circ\theta\|_2}\,e_1 .
\]
A constant shift from $\theta\equiv0$ changes the eigenvalue and
leaves the eigenfunction unchanged. A perturbation with
$\int_0^1\theta(t)\,dt=0$ changes the shape of the eigenfunction
while keeping the eigenvalue fixed to first order. On this restricted
class the leading minimax risk ratio for the eigenfunction under
squared $L^2$ loss up to sign is the same as for the covariance.

For shape alone, the $n^{-1}$ term disappears. For fixed small
$\epsilon$ the flat risk has order $(nm)^{-2\beta/(2\beta+1)}$ at
independent uniform times, with an additional $m^{-2\beta}$ on a
common quasiuniform grid. To see why, assign the score $2$ to $y_1$
and $-1$ to the other vertices. The conditional mean score for subject
$i$ is $\gamma S_i+(1+\gamma S_i)\theta(t)$. Since $\theta$ integrates
to zero, the time average of this function is $\gamma S_i$, which
also determines the scale $1+\gamma S_i$. The relation persists after
averaging over subjects. We can therefore estimate the offset from the
pooled scores, subtract it and divide by the estimated scale to recover
the shape.

The risks for an eigenvalue and its eigenspace need not change by
the same factor. To see this, let each subject follow a constant
path at one of three points observed without noise. At distance $r$ from $o$ take
directions $(1,0)$ and $(-c,\pm\sqrt{1-c^2})$, with $1/2<c<1$ and
probabilities $(c,1/2,1/2)/(1+c)$. The eigenvalues are $r^2c$ and
$r^2(1-c)$. Moving equal amounts of probability from the two side
points to the first changes the eigenvalues while preserving the
axes. Moving probability from one side point to the other rotates the
axes while preserving the eigenvalues to first order.

Let both probability contrasts vary on the $n^{-1/2}$ scale. At $r=0.8$ and
$c=0.68$ the local asymptotic minimax risk coefficients relative to
the plane are
\begin{center}
\begin{tabular}{@{}lrr@{}}
\toprule
Geometry & Second eigenvalue & Its rank-one projector\\
\midrule
Hyperbolic plane ($\mathcal K=-1$) & 1.591 & 1.243\\
Euclidean plane ($\mathcal K=0$) & 1.000 & 1.000\\
Unit sphere ($\mathcal K=1$) & 0.453 & 0.692\\
\bottomrule
\end{tabular}
\end{center}
On the unit sphere the risk for the second eigenvalue falls by more
than half, while the risk for its direction falls by about a third.
Supplement~\ref{pf:cor:functional-direction-geometry} gives the spectral calculations.

In Figure~\ref{fig:three-point-geometry} the center moved because
the distribution changed. In estimating covariance we face a second
source of displacement. Even with the distribution fixed, we usually
have to estimate the mean before forming pairs of logarithms. An
error in the fitted center then affects both members of every pair.

To isolate this effect, let $C(p)$ be the expected outer product
of the two transported logs at distinct visits of one subject,
conditional on the visit times, with both logs based at the curve
$p$ in place of the true center $q$. Thus $C(q)=C$. The discrepancy
$C(p)-C$ isolates the error due to centering before any smoothing
or sampling error enters.

In the Euclidean identity chart, moving the center translates every
observation at a given time by the same vector. The linear terms
vanish on taking expectations, leaving $C(p)-C=(p-q)\otimes(p-q)$.
On a manifold, two observations can respond differently to the same shift.

\begin{figure}[!htb]
\centering
\includegraphics[width=.80\linewidth]{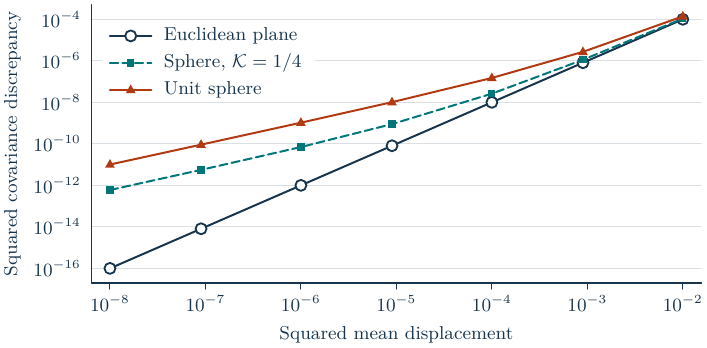}
\caption{Effect of displacing the center in the four-point
distribution. Each point gives the squared population discrepancy
$\|C(p_\eta)-C\|_{\HS}^2$ at a prescribed squared displacement
$\eta^2$. On these logarithmic scales the slope near the left edge
is two on the plane and approximately one on each sphere.}
\label{fig:geometry-population-sensitivity}
\end{figure}

To see the effect, give equal probability to the four points obtained
by exponentiating $0.35(2,\pm1)$ and $0.35(-2,\pm1/2)$ at $o$.
Each subject stays at the selected point, observed without noise.
The mean is $o$. Keep the distribution fixed and move the center
used for the logs to $p_\eta=\Exp_o(\eta e_1)$.
Figure~\ref{fig:geometry-population-sensitivity} compares the resulting
discrepancy on the plane and on two spheres.

On the plane the squared discrepancy $\|C(p_\eta)-C\|_{\HS}^2$ is
$\eta^4$. On both spheres in this example it is of order $\eta^2$
for small $\eta$. Halving a small centering error thus reduces the
squared discrepancy by a factor of sixteen on the plane but only
about four on these spheres.

On a curved surface the center derivative $D_uF(u,y)$ can vary with
the observation $y$. To measure how far the transported logs depart
from a common translation, put
\[
 \Gamma_g=\sup_{u,y}
 \left\|D_uF(u,y)+\mathcal T_{\psi(u)\to o}d\psi_u\right\|_{\op}.
\]
The following bound holds on the regular neighborhood of Section~2.2,
including manifolds of variable curvature.

\begin{theorem}[Effect of estimating the center]\label{thm:curvature-covariance-risk}
Under Assumptions~\ref{ass:design}(i), \ref{ass:chart}, \ref{ass:mean}
and~\ref{ass:pairs}, every measurable curve $p$ taking values in $\mathcal D$
satisfies
\[
 \|C(p)-C\|_{\HS}
 \le 2B\Gamma_g\|p-q\|_{L^2}+L_F^2\|p-q\|_{L^2}^2 .
\]
If Assumption~\ref{ass:cov}(i) also holds, fit $\widehat q$ on $n_0$ separate
subjects as in Section~\ref{sec:proposed-method}. For $n_1$ covariance
subjects and $m\ge2$, with $b_\alpha=b_\alpha(n_0,m)$,
\[
 \E\|\widehat C_J^+-C\|_{\HS}^2
 \lesssim J^{-2\beta}+\frac1{n_1}+\frac J{n_1m}
 +\frac{J\log(eJ)}{n_1m(m-1)}
 +\Gamma_g^2 b_\alpha+b_\alpha^2 .
\]
The bound also holds before positive projection.
\end{theorem}

In an affine Euclidean chart $\Gamma_g=0$, so estimating the mean
adds at most $O(b_\alpha^2)$ to the risk bound. The same guarantee
extends to nearly flat regions with $\Gamma_g^2\lesssim b_\alpha$.
For fixed $\Gamma_g>0$, the bound allows a contribution of order
$b_\alpha$. The cost can be especially high for later principal
components, whose small eigengaps amplify covariance errors.

In Euclidean space we can eliminate the mean altogether, even when
subjects are observed at different times. Pair independent subjects.
At each visit index choose one member independently with equal
probability. Keep that member's observation time and multiply the
response by $\sqrt2$ for the first member or $-\sqrt2$ for the
second. The resulting observations have mean zero, and their products
at distinct visits recover $C$ in expectation. This preserves the
known-center rates even for a rough bounded mean. On a curved
manifold, the loss of this cancellation can change the rate itself,
as in Theorem~\ref{thm:rough-one} and Corollary~\ref{cor:rough-constant}.

\subsection{Comparison with Euclidean risks}

Curvature can change a risk multiplier even when the rate stays the same. To compare rates, Table~\ref{tab:main-comparison} holds the visit law, smoothness class and loss fixed in each row and replaces the manifold by an affine Euclidean chart. For a rough mean, even the powers of $n$ and $m$ in the covariance rates can differ.

In the Fourier model with independent observation times, write
\[
 R_0=b_\beta+\mathbf1_{\left\{\beta>1/4\right\}}\left\{\log\left(n\right)/\left[nm\left(m-1\right)\right]\right\}^{2\beta/\left(2\beta+1\right)} ,
 \qquad s_\delta=1\wedge\left(b_\beta+q_\beta/\delta^2\right)
\]
for the flat direct-kernel risk and the fixed-subspace rate, respectively. The superscript $E$ denotes the energy-corrected estimates in Corollary~\ref{cor:main-levels}.

\begin{table}[!htb]
\normalsize
\centering
\caption{Squared-risk rates on manifolds and in Euclidean space}\label{tab:main-comparison}
\par\smallskip
\setlength{\tabcolsep}{1.5pt}
\begin{tabular*}{\linewidth}{@{\extracolsep{\fill}}l l l l@{}}
\toprule
Target & Manifold risk & Euclidean risk & Estimator\\
\midrule
$\mu$, $d_2^2$ & $b_\alpha$ (Thm.~\ref{thm:main-mean}) & $b_\alpha$\,[a] & $\widehat\mu$ \eqref{eq:main-mean-fit}\\
$\mu$, $d_2^2$, grid & $n^{-1}+m^{-2\alpha}$ (Thm.~\ref{thm:main-mean}) & $n^{-1}+m^{-2\alpha}$\,[a] & grid interpolant\\
$\mu$, $d_\infty^2$ & $u_\alpha$ (Cor.~\ref{cor:uniform-regular-scores}) & $u_\alpha$\,[*,b] & $\widehat\mu_\infty$ \eqref{eq:uniform-mean-tuning}\\
$C$, path class & $b_\beta$ (Cor.~\ref{cor:path-sharp}) & $b_\beta$\,[*,c] & $\widehat C_{\rm dyad}$ \eqref{eq:dyadic-fit}\\
$C$, direct, $\beta\le1/4$ & $b_\beta$ (Thm.~\ref{thm:direct-rough}) & $b_\beta$\,[*,c] & $\widehat C_{\rm dyad}$ \eqref{eq:dyadic-fit}\\
$C$, direct, $\beta>1/4$ & $R_0$ (Cor.~\ref{cor:direct-sharp}) & $R_0$\,[*,c] & $\widehat C$ (Alg.~\ref{alg:main-estimation})\\
$C$, rank $\le R$ & $b_\beta$ (Thm.~\ref{thm:rank-budget-aggregation}) & $b_\beta$\,[*,d] & $\widehat C$ (Alg.~\ref{alg:main-estimation})\\
$C$, $\alpha<\beta/\left(2\beta+1\right)$ & $n^{-1}+N^{-t_d}$ (Thm.~\ref{thm:rough-one}) & $R_0$\,[*] & $\widehat C_{\rm corr}$ \eqref{eq:one-sided-fit}\\
$C$, constant & $n^{-1}+N^{-t_d^0}$ (Cor.~\ref{cor:rough-constant}) & $n^{-1}$\,[*] & $\widehat C_{\rm corr}$, $L=1$\\
$\lambda_1,\ldots,\lambda_K$ & $q_\beta$ (Cor.~\ref{cor:main-levels}) & $q_\beta$\,[*,e] & $\widehat\lambda^{\,E}$ \eqref{eq:fit-energy}\\
$f_j$, $L^\infty$, known center & $v_\beta$ (Thm.~\ref{thm:uniform-eigenfunction}) & $v_\beta$\,[*,b] & $\widehat f_j$ \eqref{eq:uniform-action-fit}\\
$P_K$, gap $\delta$ & $s_\delta$ (Cor.~\ref{cor:main-levels}) & $s_\delta$\,[*] & $\widehat P_K^{\,E}$ \eqref{eq:fit-subspace}\\
$\lambda_J$, \eqref{eq:growing-model} & $\ell_J^2\eta^2$ (Thm.~\ref{thm:growing-full}) & $\ell_J^2\eta^2$\,[*] & $\widehat\lambda_J$ \eqref{eq:fit-spectrum}\\
$P^{\left(J\right)}$, \eqref{eq:growing-model} & $J^2\eta^2+v_J$ (Thm.~\ref{thm:growing-full}) & $J^2\eta^2+v_J$\,[f] & $\widehat P$ \eqref{eq:fit-spectrum}\\
$P_J$, loss$/2J$, \eqref{eq:growing-model} & $J\log\left(J\right)\eta^2+v_J$ (Thm.~\ref{thm:growing-full}) & $J\log\left(J\right)\eta^2+v_J$\,[f] & $\widehat P$ \eqref{eq:fit-spectrum}\\
$\lambda_j$, dense, $j\asymp K$ & $K^{-a}/n$ (Thm.~\ref{thm:dense-full}) & $K^{-a}/n$\,[*] & $\lambda_j\left(\widehat C_L\right)$\\
$P^{\left(j\right)},P_K$, dense & $K^{a+2}/n$ (Thm.~\ref{thm:dense-full}) & $K^{a+2}/n$\,[*] & projectors of $\widehat C_L$\\
\bottomrule
\end{tabular*}
\par\smallskip
\begin{minipage}{.97\linewidth}
Euclidean comparisons: [a]\,\citealp{CaiYuan2011MeanPhaseTransition};
[b]\,\citealp{LiHsing2010UniformRates};
[c]\,\citealp{CaiLiYuan2026CovarianceMinimax};
[d]\,\citealp{WongZhang2019};
[e]\,\citealp{HallMullerWang2006};
[f]\,\citealp{YanYao2026FPCA}.
[*] denotes a flat specialization derived here. Letters identify Euclidean comparisons under the assumptions of the cited papers.
\par\smallskip
Squared risks under the independent design unless a grid is indicated. The $d_\infty^2$ row uses Assumption~\ref{ass:score}. The rough-mean and constant-kernel rows use the matching regimes on {manifolds of constant nonzero sectional curvature}. The other covariance rows use the Fourier basis with a known mean or $\alpha\ge\beta$. Spectral rows for fixed $K$ use the center conditions of Corollary~\ref{cor:main-levels}. The last two rows use the bounded-path class of Theorem~\ref{thm:dense-full} and unnormalized squared losses.
\end{minipage}
\end{table}

The literature comparisons in the table use several notions of regularity and risk. For the integrated mean, \citet{CaiYuan2011MeanPhaseTransition} bound the expected Sobolev energy of individual curves, whereas Assumption~\ref{ass:mean} restricts the population mean. For uniform loss, \citet{LiHsing2010UniformRates} give almost-sure bounds for the mean and fixed eigenfunctions at random times. The table reports expected squared minimax risks.

For covariance, \citet{CaiLiYuan2026CovarianceMinimax} obtain nearly univariate rates in a sparse tensor-product model. In the flat Fourier model with bounded observations and few visits, the presence of a logarithm depends on whether smoothness is imposed on paths or only on the kernel. For low-rank covariance estimation, \citet{WongZhang2019} study regularization. In the fixed-rank row, the univariate rate holds even when some positive eigenvalues approach zero.

For principal components, \citet{HallMullerWang2006} already distinguish the sampling requirements of a fixed eigenvalue and its direction. The energy correction here gives $q_\beta$ also at low smoothness. For growing indices the powers for the direction and normalized leading subspace agree with \citet{YanYao2026FPCA} at corresponding spectral decay and approximation orders. The dense-design rows allow rarely active modes and use unnormalized losses. Agreement of rates still allows different curvature multipliers for an eigenvalue and its eigenspace, as in Proposition~\ref{prop:second-geometry}.

\subsection{Phase transition}\label{subsec:phase-transition}

Once the between-subject term dominates, adding visits to the same subjects no longer improves the risk order. The number of visits needed to reach this point depends on the target and the loss. For the mean under integrated squared loss, both designs reach $n^{-1}$ at $m\asymp n^{1/\left(2\alpha\right)}$, as in \citet{CaiYuan2011MeanPhaseTransition}. Below this threshold the designs gain from extra observations in different ways. Independent observation times improve the pooled time resolution, giving $\left(nm\right)^{-2\alpha/\left(2\alpha+1\right)}$. On a common grid, even exact knowledge of every node mean would leave the interpolation term $m^{-2\alpha}$ (Theorem~\ref{thm:main-mean}).

Uniform accuracy requires denser sampling. With regular subject scores, reaching $n^{-1}$ takes $m\asymp n^{1/\left(2\alpha\right)}\log n$ under either design (Corollary~\ref{cor:uniform-regular-scores}). On a common grid, measurement noise can dominate after the nodes resolve the mean but before between-subject variation dominates \citep{BergerHermannHolzmann2025}. Without temporal regularity of the scores, even dense sampling leaves worst-case squared uniform risk of order $\left(\log n\right)/n$ (Theorem~\ref{thm:uniform-mean}).

For covariance, consider the Fourier model with independent observation times and a known mean or $\alpha\ge\beta$. When $\beta>1/4$ and only the kernel satisfies the smoothness bound, $m\asymp\log n$ suffices to attain the path rate $b_\beta\left(n,m\right)$. This rate continues to improve with additional visits until $m\asymp n^{1/\left(2\beta\right)}$, when it reaches $n^{-1}$.

For principal components, suppose the mean is known. With independent observation times and $\beta\ge1/4$, two visits per subject suffice for $n^{-1}$ risk for the fixed positive eigenvalues of Corollary~\ref{cor:main-levels}. To recover their leading subspace at a fixed boundary gap with the same risk takes $m\gtrsim n^{1/\left(2\beta\right)}$, the same sampling threshold as for the full covariance on the path class (Corollary~\ref{cor:path-sharp}). Thus a sparse design can already determine how much variation a component explains while leaving substantial uncertainty about its direction \citep{HallMullerWang2006}.

\section{Simulations}\label{sec:simulations}\label{sec:main-simulations}

We use the models and estimators of Section~\ref{sec:main-methodology}. We compare independent visits with a common grid for estimating the mean and examine how curvature affects mean and covariance error. We then vary the covariance spectrum and the number of visits to study recovery of the covariance, individual principal directions and leading subspaces.
Each stochastic design uses 500 independent repetitions. The sampling-density experiments for covariance and principal components use independent streams across settings. Methods compared within a repetition use the same observations.
For covariance we report relative squared loss $\left\|\widehat C-C\right\|_{\HS}^2/\left\|C\right\|_{\HS}^2$, including the known coefficient tail outside the fitted span.
We compute the empirical eigenvalues and directions from each fitted covariance.

\subsection{Sampling density and intrinsic mean estimation}

Take either $\mathcal M=\mathbb R^2$ or the unit sphere $\mathbb S^2$.
On the sphere, fix $o=\left(0,0,1\right)$ and an orthonormal frame $e_1,e_2$ at $o$.
Let
\[
 q_0\left(t\right)=0.06\left\{\sin\left(2\pi t\right)e_1+\cos\left(2\pi t\right)e_2\right\},\qquad
 \mu\left(t\right)=\Exp_o q_0\left(t\right),
\]
and, for independent uniform $\xi_{i1},\ldots,\xi_{i4}$ on $\left[-1,1\right]$, set
\[
 W_i\left(t\right)=0.12\left[
 \left\{\xi_{i1}+0.7\xi_{i2}\cos\left(2\pi t\right)\right\}e_1+
 \left\{0.8\xi_{i3}+0.5\xi_{i4}\sin\left(2\pi t\right)\right\}e_2\right].
\]
With radial parallel transport $P_t:T_o\mathbb S^2\to T_{\mu\left(t\right)}\mathbb S^2$
and independent $E_{ij}$ uniform on the tangent unit disk, observe
$Y_{ij}=\Exp_{\mu\left(T_{ij}\right)}\left\{P_{T_{ij}}\left[W_i\left(T_{ij}\right)+0.04E_{ij}\right]\right\}$.
The flat counterpart adds the same tangent variables to $q_0$.
Latent and observed Fr\'echet means agree in these models.
All spherical observations lie within distance $0.36$ of $o$. Within each sampling design, the plane and sphere experiments use the same visit times, latent coefficients and measurement errors.

We use $n\in\left\{120,480\right\}$ and $m\in\left\{2,8\right\}$, with independent
uniform times or the common nodes $\left(j-1/2\right)/m$.
At independent observation times, the proposed mean estimator in Table~\ref{tab:mean-sphere} uses continuous piecewise linear coordinates with initial resolution
$J_\mu=1+\left\lceil\min\left\{n^{1/4},(nm)^{1/5}\right\}\right\rceil$, the empirical Gram matrix check,
and the coordinate cube $\left[-0.6,0.6\right]^2$. Each final fit uses all $n$ subjects, with dual-gap tolerance $\min\left\{n^{-2},10^{-10}\right\}$ for the constrained fit.
For comparison, we fit a separate line on each interval, choosing from $2,3,4,5,6,8$ intervals by threefold cross-validation by subject. On the common grid both estimators interpolate the nodewise intrinsic means and extrapolate linearly to the endpoints. We also fit the local linear Fr\'echet regression of \citet{PetersenMuller2019} with a Gaussian kernel. We select its bandwidth from $0.035,0.055,0.085,0.13,0.20,0.30$ by the same cross-validation scheme, using 65 equally spaced prediction points.

\begin{table}[htbp]
\centering\setlength{\tabcolsep}{4pt}
\caption{Integrated squared geodesic loss for spherical mean estimation, multiplied by $10^4$.}\label{tab:mean-sphere}
\begin{tabular}{@{}lrrrrr@{}}
\toprule
Design & $n$ & $m$ & Proposed & Piecewise linear & \citet{PetersenMuller2019} \\
\midrule
Independent & 120 & 2 & 3.174 & 4.768 & 3.411 \\
Independent & 120 & 8 & 1.579 & 2.126 & 1.666 \\
Independent & 480 & 2 & 0.936 & 1.502 & 1.035 \\
Independent & 480 & 8 & 0.446 & 0.621 & 0.466 \\
Common & 120 & 2 & 39.110 & 39.110 & 39.109 \\
Common & 120 & 8 & 0.978 & 0.978 & 0.981 \\
Common & 480 & 2 & 38.369 & 38.369 & 38.368 \\
Common & 480 & 8 & 0.377 & 0.377 & 0.376 \\
\bottomrule
\end{tabular}
\end{table}

With two common time points (Table~\ref{tab:mean-sphere}), increasing $n$ from 120 to 480 leaves
the loss near \mbox{$3.8\times10^{-3}$}. Additional subjects give no information
between the two nodes. With two independent observation times per subject,
the Bernstein mean loss decreases from
$3.17\times10^{-4}$ to $9.36\times10^{-5}$. Eight common nodes
substantially reduce interpolation error. At independent times, the continuous fit has the lowest average loss in all four settings on both the sphere and the plane.

\subsection{Geometric coefficients and mean-induced covariance error}

To isolate geometry from smoothing, we draw one point uniformly on a geodesic circle of radius $0.8$ for each subject and hold it fixed over time. The surface has constant sectional curvature $c\in\left\{-1,0,1\right\}$. There is no observation noise.
The three geometries share angular draws, and $n\in\left\{100,400\right\}$.
The curved mean fits use the normal-coordinate cube $\left[-0.3,0.3\right]^2$;
the flat mean is the unrestricted arithmetic mean.
At $n=400$, the ratios of average loss to that on the plane are $0.8234$ on the hyperbolic plane and $1.2659$ on the sphere. The corresponding ratios of the theoretical coefficients are $0.8229$ and $1.2668$ (Table~\ref{tab:geometry-risk-ratio}).

\begin{table}[htbp]
\centering\setlength{\tabcolsep}{4pt}
\caption{Mean estimation at three curvatures: theoretical risk ratios and ratios of average losses relative to the paired flat sample.}\label{tab:geometry-risk-ratio}
\begin{tabular}{@{}lrrrr@{}}
\toprule
$c$ & Information coefficient & Theoretical ratio & $n=100$ & $n=400$ \\
\midrule
-1 & 0.5266 & 0.8229 & 0.8249 & 0.8234 \\
0 & 0.6400 & 1.0000 & 1.0000 & 1.0000 \\
1 & 0.8107 & 1.2668 & 1.2631 & 1.2659 \\
\bottomrule
\end{tabular}
\end{table}

In Figure~\ref{fig:geometry-population-sensitivity}, the center moves from $o$ to
$\Exp_o(\eta e_1)$. We use displacements of $0.0001$, $0.0003$,
$0.001$, $0.003$, $0.01$, $0.03$ and $0.1$. For the two spheres in
the figure, the transported second moment has a nonzero derivative
$D_c$ at $\eta=0$, where $c$ is the curvature. For the four support vectors $z_j$, set $u_j=z_j/\left\|z_j\right\|$. Then
\[
 D_c=-\tfrac14\sum_{j=1}^4
 \left\{\left(H_j e_1\right)z_j^\top+z_j\left(H_j e_1\right)^\top\right\},\quad
 H_j=u_j u_j^\top+h_c\left(\left\|z_j\right\|\right)\left(I-u_j u_j^\top\right).
\]
Here $h_c$ is the transverse Hessian factor. At the stated scale, $\left\|D_1\right\|_F^2/\left\|D_{1/4}\right\|_F^2=17.12$. As the four vectors shrink by a common factor, this ratio tends to 16 because the identity terms cancel by $\sum_j z_j=0$, and $h_c\left(s\right)=1-cs^2/3+O\left(s^4\right)$.

\subsection{Covariance and principal component estimation}

For the covariance experiments we return to the spherical mean $\mu\left(t\right)=\Exp_o q_0\left(t\right)$ and the observation
mechanism of the sinusoidal example, with independent uniform times. Let $\phi_1=1$,
$\phi_{2r}=\sqrt2\cos\left(2\pi rt\right)$ and
$\phi_{2r+1}=\sqrt2\sin\left(2\pi rt\right)$. The decaying process is
\[
 W_i\left(t\right)=\frac{0.22}{2\zeta\left(9/4\right)}
 \sum_{l=1}^{128}l^{-9/4}\phi_l\left(t\right)
 \left\{\xi_{il1}e_1+\tfrac12\xi_{il2}e_2\right\},
\]
with independent uniform coefficients on $\left[-1,1\right]$ and covariance
smoothness $\beta=5/4$. Its exact finite-series covariance is the
target. The mixed-frequency process has $\beta=1$ and
\[
 u\left(t\right)=\frac{\phi_1\left(t\right)+0.35\phi_{16}\left(t\right)}{\sqrt{1+0.35^2}},\qquad
 W_i\left(t\right)=0.06\xi_{i1}u\left(t\right)e_1+0.035\xi_{i2}e_2.
\]
Its low--high interaction is larger than its high--high coefficient.
For the comparison at fixed sampling density, we use $n=300$, $m\in\left\{2,8\right\}$ and a 32-function Fourier representation for both models.

Our covariance estimator (Proposed in Table~\ref{tab:genuine-covariance-comparison}) uses Algorithm~\ref{alg:main-estimation} with $R=8$, $B=1.5$, $\alpha=2$, the specified covariance order $\beta$ and mean-fitting cube $\left[-0.2,0.2\right]^2$.
We use the same mean fit within each group at its own sample size. For $J_H,J_0,J$ we round the displayed scales up to the nearest integer and set $\tau=M\sqrt{v_n}$. We take $\left(c_1,\ldots,c_5\right)=\left(1/8,1,2,5/2,4\right)$ and cap the pooled cutoffs at 32. At $n=300$, each role receives 75 subjects per rotation. For frame estimation, the first $10\left\lfloor n_A/10\right\rfloor$ subjects form five pairs of equally sized groups: here seven subjects estimate the mean and seven estimate the covariance in each pair, leaving five unused. Each of the five training groups has 15 subjects. The numerical dual-gap tolerance for each mean fit is $\min\left\{n_0^{-2},10^{-10}\right\}$, using that fit's sample size. We use a fixed convention for signs and ties and complete the frame through zero eigenvalues when needed.

We compare with the covariance smoother of \citet{DaiLinMuller2021}, using the authors' implementation, and the intrinsic local linear smoother of \citet{ShaoLinYao2022}, which transports residuals to each target pair before smoothing. We also compare three ways to smooth the covariance coefficients: hyperbolic-cross truncation keeps frequency pairs with $kl\leq J$, rectangular truncation keeps $k,l\leq J$, and the mixed-smoothness penalty divides coefficient $\left(k,l\right)$ by $1+\tau\left(kl\right)^{2\beta}$. For all five comparators, we estimate the mean on $n/3$ subjects and the covariance on the remaining $2n/3$. Threefold cross-validation by subject selects the bandwidth from $0.015,0.025,0.04,0.065,0.10,0.16,0.28,0.48$. The same folds select the hyperbolic-cross cutoff from $1,2,3,5,8,12,20,32$, the rectangular cutoff from $1,2,3,4,6,10,20,32$, or the penalty from eight logarithmically spaced values between $10^{-10}$ and $10^{-1/2}$, as appropriate.

\begin{table}[htbp]
\centering\setlength{\tabcolsep}{3pt}
\caption{Mean relative squared Hilbert--Schmidt loss for covariance estimation with $n=300$ and $m=8$.}\label{tab:genuine-covariance-comparison}
\begin{tabular}{@{}lrr@{}}
\toprule
Method & Decaying spectrum & Mixed frequency \\
\midrule
Proposed & 0.0114 & 0.0611 \\
\citet{DaiLinMuller2021} & 0.0141 & 0.1323 \\
\citet{ShaoLinYao2022} & 0.0142 & 0.1323 \\
Hyperbolic-cross truncation & 0.0139 & 0.1007 \\
Rectangular truncation & 0.0133 & 0.1978 \\
Mixed-smoothness penalty & 0.0206 & 0.1373 \\
\bottomrule
\end{tabular}
\end{table}

The proposed estimator has the lowest average loss in both models (Table~\ref{tab:genuine-covariance-comparison}). For the decaying spectrum, the smallest pooled cutoff retains only the first frequency block. For the mixed-frequency model, the cutoff $\lceil 5J_H/2\rceil=18$ retains the interaction between the first and sixteenth basis functions. We used some of these samples to select the mean resolution rule and pooled cutoffs. On 500 fresh samples per model, the resulting mean losses were $0.0112$ and $0.0615$, respectively.

For the decaying spectrum, the summed squared error of the first three estimated eigenvalues falls from $3.82\times10^{-8}$ at $m=2$ to $2.25\times10^{-8}$ at $m=8$.

To study sampling density in the mixed-frequency model, we take $n=100,200,400$ and compare the proposed estimator with the same two cross-validated truncation estimators. Each subject has $m=2$, $m=\left\lceil\sqrt n\right\rceil$, or $m=\left\lceil n^{2/3}\right\rceil$ independent visits. The middle schedule follows the transition scale for fixed rank and $\beta=1$ in Theorem~\ref{robust:thm:marginfree}.

\begin{figure}[htbp]
\centering\includegraphics[width=\linewidth]{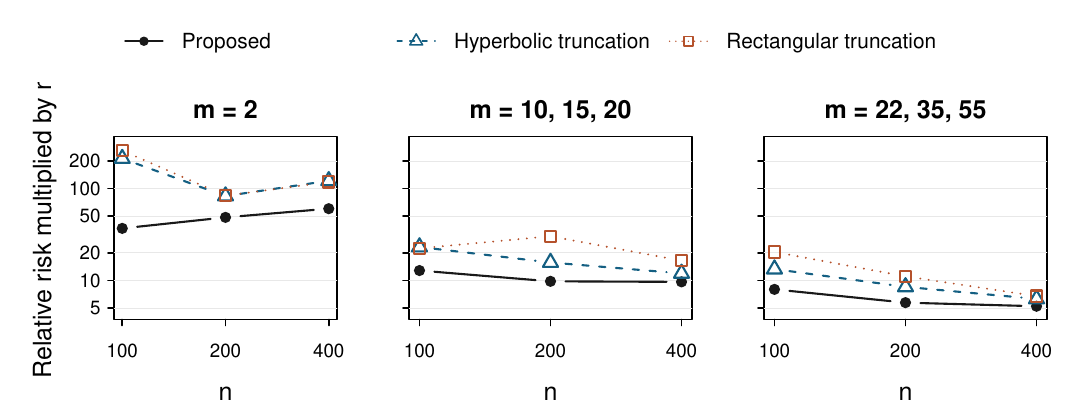}
\caption{Mean relative squared Hilbert--Schmidt loss multiplied by $n$ in the mixed-frequency model. The panels share a logarithmic vertical scale.}\label{fig:cov-density}
\end{figure}

Figure~\ref{fig:cov-density} plots relative covariance loss multiplied by $n$, so a horizontal curve represents loss proportional to $n^{-1}$. At $n=400$, increasing $m$ from 2 to 20 and then to 55 reduces the proposed estimator's mean relative loss from $0.151$ to $0.0241$ and $0.0131$. When $n$ increases from 200 to 400, the scaled losses are $9.78$ and $9.65$ at the boundary, and $5.73$ and $5.24$ above it.

For this mixed-frequency covariance, the proposed fit has the smallest average loss in all nine settings.

A rank-three design varies the alignment of the covariance range with a prescribed frame.
Define $f_1=e_1$, $f_2=\phi_2e_1$, $f_3=e_2$ and
$h_1=\phi_3e_1$, $h_2=\phi_4e_1$, $h_3=\phi_3e_2$.
For $\rho\in\left\{0.8,0.35\right\}$, set
\[
\begin{gathered}
u_k=\rho f_k+\sqrt{1-\rho^2}h_k,~W_i\left(t\right)=0.04\sum_{k=1}^3s_k\zeta_{ik}u_k\left(t\right),~\left(s_1,s_2,s_3\right)=\left(0.9,0.6,0.35\right),
\end{gathered}
\]
where the $\zeta_{ik}$ are independent uniform variables on
$\left[-\sqrt3,\sqrt3\right]$. The eigenvalues are $0.04^2s_k^2$, while
compression to the prescribed frame is $\rho^2\diag\left(0.04^2s_k^2\right)$.

At $\rho=0.35$, each loading has squared norm $1-\rho^2$ outside the prescribed frame, and the block with both indices outside the frame accounts for $77.00\%$ of the squared covariance norm. At $n=600$ and $m=8$, the proposed estimator has mean relative loss $0.0195$ without using the true rank. The rectangular series estimator uses the true rank to retain the three largest nonnegative eigenvalues and has loss $0.0194$.

The rank-three model fixes the number of principal directions. To examine recovery further down a decaying spectrum as sampling becomes denser, we use a known constant mean on the unit sphere. Write $c_j\left(t\right)=\sqrt2\cos\left(2\pi jt\right)$. Each subject varies along one geodesic and carries two adjacent frequencies, $H$ and $H+1$, with independent random signs. Take $\Pr\left(H\ge j\right)=j^{-2}$ for $j\ge1$, write $p_j=\Pr\left(H=j\right)$ and set $p_0=0$. When frequency $j$ is present, its coefficient has magnitude $0.045j^{-3/2}/\sqrt{p_{j-1}+p_j}$. Thus $c_j$ along the geodesic is an eigenfunction and $\lambda_j=0.045^2j^{-3}$. At each independent uniform visit we add an independent uniform error on $\left[-0.02,0.02\right]$ to the signed tangent coordinate before applying the exponential map.

We estimate the eigenvalues and projectors of the square Fourier fit $\widehat C_L$ in Theorem~\ref{thm:dense-full}. Products of Fourier scores averaged over separate visit halves remove the diagonal noise contribution. We set $\beta=1.1$, $K=\left\lfloor2.9\left(n/100\right)^{0.08}\right\rfloor$ and use $L=2\left\lceil\left(nK^3\right)^{1/\left(2\beta\right)}/2\right\rceil+1$ real Fourier functions.
At the same resolution $L$, we compare two visits per subject with the smallest even $m\ge L\vee K^3$. The latter choice follows the density condition in Assumption~\ref{ass:dense}.

\begin{table}[htbp]
\centering\small\setlength{\tabcolsep}{6pt}
\caption{Spectral recovery at index $K$. The eigenvalue error is the mean squared error divided by $\lambda_K^2$. The remaining columns give mean squared Hilbert--Schmidt errors for the rank-one projector onto the $K$th eigenfunction and the projector onto the leading $K$-dimensional principal subspace.}\label{tab:spectrum-density}
\begin{tabular}{@{}rrrrrr@{}}\toprule
$n$ & $K$ & $m$ & Eigenvalue & Direction & Leading subspace\\
\midrule
100 & 2 & 2 & 41.7 & 1.87 & 2.33 \\
100 & 2 & 24 & 0.051 & 0.375 & 0.398 \\
\addlinespace
200 & 3 & 2 & 591 & 1.97 & 4.39 \\
200 & 3 & 52 & 0.136 & 0.934 & 1.07 \\
\addlinespace
400 & 3 & 2 & 481 & 1.98 & 4.3 \\
400 & 3 & 72 & 0.027 & 0.304 & 0.373 \\
\bottomrule
\end{tabular}
\end{table}

Table~\ref{tab:spectrum-density} compares the two sampling schedules at $K=2$ and $K=3$. With two visits, the direction error at each target index is close to its maximum of two. At $n=400$ and $K=3$, increasing $m$ from 2 to 72 reduces the third-direction error from 1.98 to 0.304 and the leading subspace error from 4.30 to 0.373. At 72 visits the first-direction error is 0.0084.

\section{Reconstructing early North Atlantic\texorpdfstring{\\}{ }cyclone pathways}
\label{sec:cyclone-application}
How much of a storm's motion can be recovered from four or eight recorded positions?
North Atlantic cyclone tracks vary both in where they begin and in how they move \citep{NakamuraEtAl2009,KossinCamargoSitkowski2010,ColbertSoden2012}.
We first describe regional differences in the complete tracks, then withhold positions and compare reconstructions with the complete records.

We used the North Atlantic IBTrACS v4r01 file downloaded on 14 November 2026 \citep{KnappEtAl2010,IBTrACS2024}. For 1980--2024, we selected the main HURDAT Atlantic track and original USA positions at 00, 06, 12 and 18 UTC (USA \texttt{IFLAG} O, I or V; \citealp{IBTrACS2025Documentation}). Hour zero is the first tropical-storm or hurricane report. We required all 13 positions through hour 72, regardless of later storm status, to lie within the $40^\circ$ cap centered at $o=\left(25^\circ\mathrm N,60^\circ\mathrm W\right)$. Of 730 storms, 128 lacked a qualifying report, 136 lacked a complete segment, six left the cap and five lacked the required main track. Of the 455 retained storms, 218 started west of $60^\circ$W and 237 on or east of it.

\begin{figure}[htbp]
\centering\includegraphics[width=\linewidth]{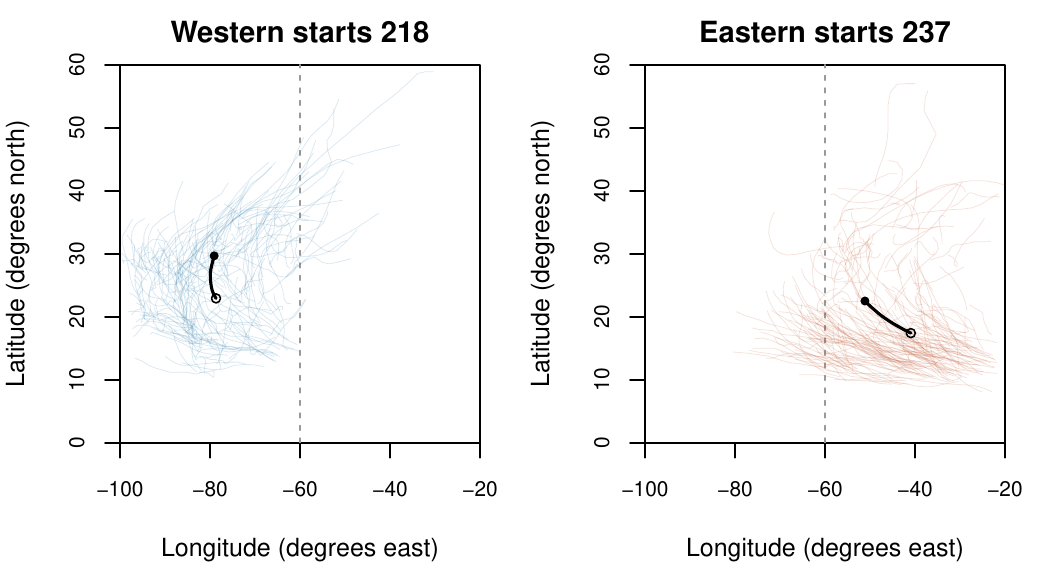}
\caption{All retained 72-hour paths grouped by starting longitude.
Black curves are regional intrinsic means; open and filled circles mark
hours 0 and 72. The dashed line marks $60^\circ$W.}
\label{fig:cyclone-geography}
\end{figure}

\begin{figure}[!htb]
\centering\includegraphics[width=.95\linewidth]{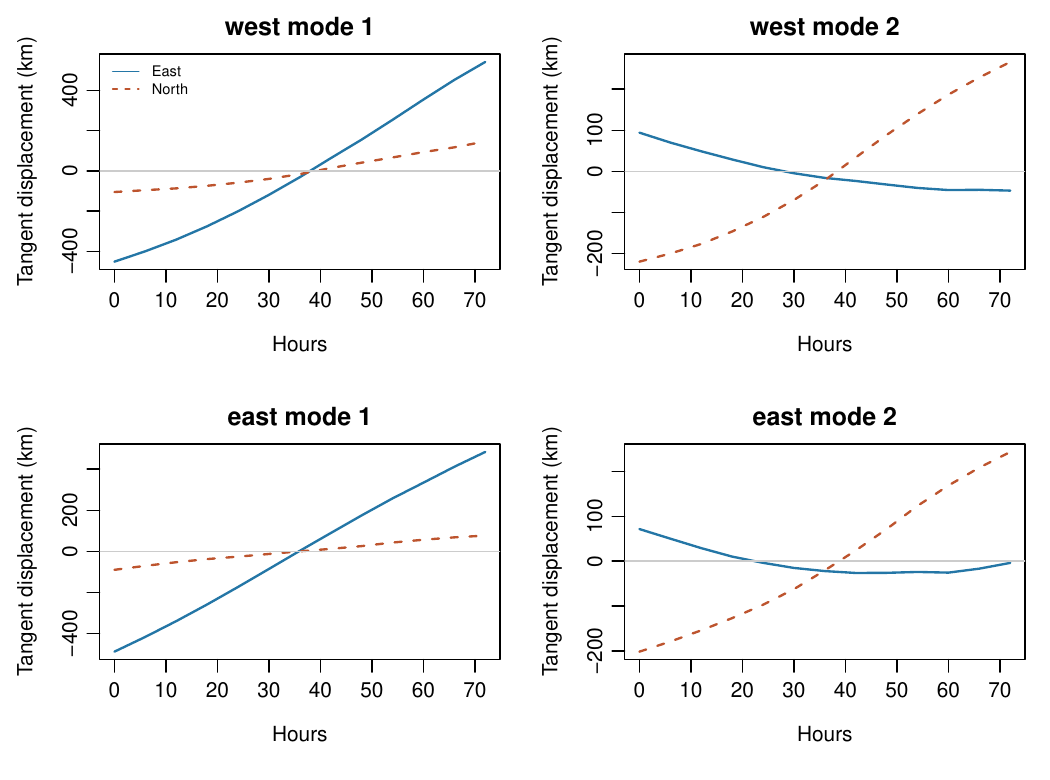}
\caption{The first two complete-record motion modes in each region,
expressed in the common anchor frame and multiplied by their empirical
standard deviations. Signs follow a fixed endpoint-change convention.}
\label{fig:cyclone-motion}
\end{figure}

For each region, we fit nodewise intrinsic means in $\left[-0.4,0.4\right]^2$ and transport residuals to the east/north frame at $o$. Subtracting each track's average tangent vector over its 13 equally weighted positions isolates motion from average location. Western storms moved predominantly north and eastern storms predominantly west (Figure~\ref{fig:cyclone-geography}; Table~\ref{tab:cyclone-geography}). The first two directions explain over 93\% of the motion variation in each region; Figure~\ref{fig:cyclone-motion} shows these modes.

\begin{table}[htbp]
\centering\setlength{\tabcolsep}{4pt}
\caption{Complete-track summaries by starting longitude. East and north are components of the endpoint logarithm in the starting geographic frame (Earth radius 6371 km). Motion share is the percentage of total variance due to motion; the final column gives the share of motion variance in its first two modes.}\label{tab:cyclone-geography}
\begin{tabular}{@{}lrrrrr@{}}
\toprule
Region & Storms & East (km) & North (km) & Motion share (\%) & First two (\%) \\
\midrule
Pooled & 455 & -538.2 & 623.8 & 3.51 & 95.38 \\
West & 218 & -39.5 & 750.6 & 8.47 & 93.48 \\
East & 237 & -1048.2 & 597.3 & 6.06 & 95.35 \\
\bottomrule
\end{tabular}
\end{table}

We pool the storms and retain a uniform subset of four or eight positions per track, with the four positions nested in the eight.
We fit each method to the retained positions. For the proposed estimator, we split the storms into groups of 114, 114, 114 and 113 and average over the four assignments of roles.
We use discrete orthonormal Legendre features, $R=8$, $B=1.5$, smoothness two and the cube $\left[-0.4,0.4\right]^2$.
On the 13-node grid, each rotation combines the two estimates in \eqref{eq:two-candidates}. The inclusion probabilities are $m/13$ for a single time and $m\left(m-1\right)/\left(13\cdot12\right)$ for a pair of distinct times. We weight each contribution by the reciprocal of its inclusion probability.
For the two truncation estimators and the smoother of \citet{ShaoLinYao2022}, we select the cutoff or bandwidth by validation and average three cyclic fits using groups of 152, 152 and 151 storms.

We compare all estimates with the pooled fit to the 13 positions on each of the 455 complete tracks.
For each covariance, we normalize squared errors by the squared norm of the pooled estimate. Motion accounts for 3.51\% of the total variation in these tracks (Table~\ref{tab:cyclone-geography}). A small error for the full covariance can therefore coexist with a large relative error for motion.

With eight positions per storm, the smoother of \citet{ShaoLinYao2022} gives the smallest error for the full covariance (Table~\ref{tab:cyclone-covariance}). The proposed estimator gives the smallest errors for motion covariance and its leading subspace. With four positions, the smoother gives the smallest errors for both covariances, and rectangular truncation gives the smallest subspace error.

\begin{table}[htbp]
\centering\setlength{\tabcolsep}{4pt}
\caption{Reconstruction errors under full-covariance validation, averaged over 500 nested thinnings and multiplied by $10^2$. Motion subspace loss is $\left\|\widehat P_2-\overline P_2\right\|_{\mathrm{HS}}^2/4$.}\label{tab:cyclone-covariance}
\begin{tabular}{@{}rlrrr@{}}
\toprule
$m$ & Method & Covariance & Motion covariance & Motion subspace \\
\midrule
4 & Proposed & 0.683 & 25.611 & 44.073 \\
4 & \citet{ShaoLinYao2022} & 0.211 & 22.966 & 20.718 \\
4 & Hyperbolic-cross truncation & 0.509 & 35.206 & 21.512 \\
4 & Rectangular truncation & 0.515 & 45.437 & 19.656 \\
\addlinespace
8 & Proposed & 0.386 & 3.737 & 2.307 \\
8 & \citet{ShaoLinYao2022} & 0.072 & 5.526 & 6.281 \\
8 & Hyperbolic-cross truncation & 0.175 & 22.012 & 12.240 \\
8 & Rectangular truncation & 0.152 & 7.179 & 8.046 \\
\bottomrule
\end{tabular}
\end{table}

In the pooled complete tracks the first two directions explain 98.33\% of total variation. After removal of the constant temporal component, the three largest eigenvalues are $0.003441$, $0.000627$ and $0.000098$; the gap between the second and third is 12.40\% of the motion trace.

With all 13 positions observed, the proposed full-criterion fit has
full and motion covariance discrepancies 0.00216 and 0.00915. Its mean
squared distance from the pooled mean is 0.26 $\mathrm{km}^2$.

\section{Concluding remarks}\label{sec:main-conclusion}

Our minimax results identify when the sampling rates for real-valued curves carry over to manifold-valued curves. Under integrated squared loss, the intrinsic mean has the same sparse-to-dense transition as its Euclidean counterpart. In the three-point experiment, curvature changes the mean and covariance risks in opposite directions. With a rough mean, curvature can change the rate itself even for a covariance that is constant in time. Correcting one member of each observation pair attains the sharp rate in the nonflat settings of Theorem~\ref{thm:rough-one}. Two visits per curve can suffice to estimate fixed positive eigenvalues at the parametric rate, while estimating their leading subspace can require increasingly many visits. In the cyclone study, the choice of estimator at eight positions per storm depends on whether we seek to recover overall variation or the leading patterns of motion.

When the mean is rough, the sharp covariance rate remains open in some higher-dimensional regimes and on manifolds of variable curvature. In the latter case, the effect of a shift in the mean on the log coordinates varies along the curve, complicating the lower bound. It would also be of interest to allow the visit times to depend on the latent curve. If subjects are seen more often in certain regions of the manifold, those regions are overrepresented in the data. The question is what information about the visit process is needed to identify the population mean and covariance. Another extension is to compare principal components across populations with different mean curves. Their directions lie in different tangent spaces, and the comparison can depend on the paths along which the directions are transported.

\section*{Supplementary materials}
This supplement contains technical lemmas, further results on curvature and proofs of all results stated in the main paper.

\section*{Acknowledgments}
 Qirui Hu's research was supported by National Natural Science Foundation of China (NSFC) (Grant Nos.12601520), the Shanghai Engineering Research Center of Finance Intelligence (Grant No.~19DZ2254600) and by TRR 391 \textit{Spatio-temporal Statistics for the Transition of Energy and Transport} (Project number 520388526) funded by the Deutsche Forschungsgemeinschaft (DFG, German Research Foundation).

\section*{Statement on AI use}
The authors used OpenAI's ChatGPT to revise and polish the English and assist in checking mathematical proofs. They used OpenAI's Codex to prepare the LaTeX files in the journal format. The authors take full responsibility for the manuscript.

\end{document}